\documentclass[11pt]{article}
\usepackage[T1]{fontenc}
\usepackage{lmodern}
\usepackage[english]{babel}
\usepackage{graphicx}
\usepackage{caption}
\usepackage[numbers,sort&compress]{natbib}
\usepackage{enumerate}
\usepackage{tikz}
\usepackage{pgfplots}
\usepackage{amscd}
\usepackage{amsmath}
\usepackage{latexsym}
\usepackage{amsfonts}
\usepackage{amssymb}
\usepackage{amsthm}
\usepackage{verbatim}
\usepackage{mathrsfs}
\usepackage{enumerate}
\usepackage{hyperref}
\usepackage{xcolor}

\usepackage[numbers,sort&compress]{natbib}
\usepackage{appendix,diagbox,booktabs,float}
\usepackage{enumerate,makecell}
\usepackage{amscd}
\usepackage{amsmath}
\usepackage{latexsym}
\usepackage{amsfonts}
\usepackage{amssymb}
\usepackage{amsthm}
\usepackage{bm}
\usepackage{verbatim}
\usepackage{mathrsfs}
\usepackage{enumerate}
\usepackage{hyperref}
\theoremstyle{plain}
\theoremstyle{definition}\newtheorem{theorem}{Theorem}[section]
\theoremstyle{plain}\newtheorem{lemma}[theorem]{Lemma}
\theoremstyle{plain}\newtheorem{coro}[theorem]{Corollary}
\theoremstyle{plain}
\theoremstyle{remark}
\theoremstyle{definition}
\usepackage{xcolor}
\newcommand{\FigureColumnWidth}{0.48\linewidth}
\newcommand{\AllTikzScale}{1.00}
\pgfkeys{/nsfigure/scale/all/.store in=\AllTikzScale,
  /nsfigure/scale/1/.initial=1.00,
  /nsfigure/scale/2/.initial=1.00,
  /nsfigure/scale/3/.initial=1.00,
  /nsfigure/scale/4/.initial=1.00,
  /nsfigure/scale/5/.initial=1.00,
  /nsfigure/scale/6/.initial=1.00}
\newcommand{\SetFigureScale}[2]{\pgfkeys{/nsfigure/scale/#1={#2}}}
\SetFigureScale{all}{1.00} 
\SetFigureScale{1}{1.00} 
\SetFigureScale{2}{1.00} 
\SetFigureScale{3}{1.00} 
\SetFigureScale{4}{1.00} 
\SetFigureScale{5}{1.00} 
\SetFigureScale{6}{1.00} 

\newcommand{\wred}[1]{\textcolor{black}{#1}}

\newcommand{\norm}[1]{\left\|#1\right\|}

\newcommand{\B}{\Big}

\newcommand{\be}{\begin{equation}}
\newcommand{\ee}{\end{equation}}
\newcommand{\ba}{\begin{aligned}}
	\newcommand{\ea}{\end{aligned}}

\newcommand{\f}{\frac}

\newcommand{\ben}{\begin{enumerate}}
	\newcommand{\een}{\end{enumerate}}

\newcommand{\Rmnum}[1]{\expandafter\@slowromancap\romannumeral #1@}

\allowdisplaybreaks

\numberwithin{equation}{section}
\begin{document}
	\title{On higher  integrability
and differentiability of solutions to the Navier-Stokes equations under the supercritical regularity
  }
	\author{Yanqing Wang\footnote{ Department of Mathematics and Information Science, Zhengzhou University of Light Industry, Zhengzhou, Henan  450002,  P. R. China Email: wangyanqing20056@gmail.com}\; ~~
Wei Wei\footnote{School of Mathematics and Center for Nonlinear Studies, Northwest University, Xi'an, Shaanxi 710127,
P. R. China Email: ww5998198@126.com  }
~~and~~ Yulin Ye\footnote{  School of Mathematics and Statistics,
Henan University,
Kaifeng, 475004,
P. R. China Email: ylye@vip.henu.edu.cn   }}
 \date{}
 \maketitle

\begin{abstract}
In this paper, we present the quantitative higher
  integrability
and differentiability of solutions to the Navier-Stokes equations under the supercritical regularity of the velocity and the gradient of the velocity. The precisely higher
 integrability of solutions to the Navier-Stokes equations is also derived
with supercritical assumptions of the pressure and its gradient.
As a by-product, we  obtain exact   Hausdorff dimension of spatial singular set of the Navier-Stokes equations
with supercritical assumptions, which generalizes Barker and Wang's work \cite[J.  Differential Equations.   365, 2023]{[BW]} and partially answers a question  raised by
Robinson and  Sadowski  \cite[Commun. Math. Phys. 309, 2012]{[RS]}.

\end{abstract}
	\section{Introduction}
	\label{intro}
	\setcounter{section}{1}\setcounter{equation}{0}
The motion of the incompressible fluid in $\mathbb{R}^3$ is governed by
  the following non-stationary Navier-Stokes equations
\be\label{NS}\left\{\ba
&u_{t}- \Delta u+u\cdot \nabla u+ \nabla \Pi =0, ~~\text{in}~~~~\mathbb{R}^{3}\times(0,\,T), \\
&\text{div}\, u=0~~~~~~~~~~~~~~~~~~~~~~~~~~~~\text{in}~~~~\mathbb{R}^{3}\times(0,\,T), \\
&u|_{t=0}=u_{0}(x)~~~~~~~~~~~~~~~~~~~~~~\text{on} ~~~~ \mathbb{R}^{3}\times\{t=0\}.
\ea\right.\ee
 Here the unknown vector $u=(u_{1},u_{2},u_{3})$   represents the  velocity  of the fluid and the
scalar function $\Pi$  stands for the pressure of the flow, respectively.
The  initial data   $u_{0}(x)$ satisfies  the divergence-free condition.

It is well-known that full regularity of a weak solution  $(u, \Pi)$ of the 3D Navier-Stokes equations is proved on $[0,T)$ if it  satisfy one of the following critical regular conditions
   \begin{enumerate}[(1)]
 \item Serrin \cite{[Serrin]}, Struwe \cite{[Struwe]}, Escauriaza,  Seregin and  \v{S}ver\'{a}k \cite{[ESS]}:
  \be \label{serrin1}
  u\in  L^{p} (0,T;L^{q}( \mathbb{R}^{3})) ~~~ \text{with}~~~~2/p+3/q=1, ~~q\geq3.
  \ee
 \item  Beirao da Veiga \cite{[Beirao da Veiga]}:
  \be \label{serrin2}
  \nabla u\in  L^{p} (0,T;L^{q}( \mathbb{R}^{3})) ~~~ \text{with}~~~~2/p+3/q=2 , ~~q>3/2.
  \ee
 \item  Berselli and  Galdi \cite{[BG]},   Struwe \cite{[Struwe2]}, Zhou \cite{[Zhou1],[Zhou2]}:
  \be \label{serrin3}
 \Pi \in  L^{p} (0,T;L^{q}( \mathbb{R}^{3})) ~~~ \text{with}~~~~2/p+3/q=2 , ~~q>3/2.
  \ee
\item Berselli and  Galdi \cite{[BG]},   Struwe \cite{[Struwe2]}, Zhou \cite{[Zhou1],[Zhou2],[Zhou3]}:
  \be \label{serrin4}
 \nabla\Pi \in  L^{p} (0,T;L^{q}( \mathbb{R}^{3})) ~~~ \text{with}~~~~2/p+3/q=3 , ~~q>1.
  \ee
  \end{enumerate}
The supercritical regularity of weak solutions in the Navier-Stokes equations means the partial regularity such as the fractal dimension of possible singular points set $ \mathcal{{S}}$ in the Navier-Stokes equations.
In this direction, the famous Caffarelli-Kohn-Nirenberg  theorem in \cite{[CKN]} states that    $\mathcal{P}^{1}(\mathcal{{S}})=0$ when $u\in L^p(0,T; L^{q}({\mathbb{R}}^3))$ with $2/p+3/q=\f32$, where $\mathcal{P}^{d}(\Omega)$ denotes the $d$ dimension Hausdorff measure of the set $\Omega\times I$.
Gustafson, Kang and  Tsai \cite{[GKT]} established $\varepsilon$-regularity criteria to show that if $u\in L^m(0,T; L^{\ell}(\Omega))$, then $\mathcal{P}^{d}(\mathcal{{S}})=0,$ where
$$
d=\left\{\ba
&3-m+\f{2m} {\ell}, \ell\geq m,\\
&2-m+\f{3m}{\ell}, \ell<m.
\ea\right.
$$
Robinson and Sadowski  \cite{[RS]} demonstrated that the   box-counting dimension of the set of space-time singularities is
no greater than $\max\{\omega, s\}(2/\omega +3/s-1)$ provided that $u\in L^{\omega}(0,T ; L^s (\mathbb{R}^3)),$
where $1\leq2/
\omega + 3/s \leq3/2$ and
$3 < \omega, s < \infty$. They also proved that if $\nabla u\in L^{\omega}(0,T ; L^s (\mathbb{R}^3)),$ then
$\mathcal{P}^{\omega(2/
\omega + 3/s -2)}(\mathcal{{S}})=0.$
These two interesting works rest on the $\varepsilon$-regularity criteria
of suitable weak solutions. On the other hand, Barker studied the higher integrability up to the first potential blow-up time $T^\ast$ if  $\Pi\in L^{\infty}(0,T ; L^{\f32,\infty} (\mathbb{R}^3)) $
and applied it to the study of Type 1 condition in \cite{[Barker]}. Barker and Wang \cite{[BW]} showed, for $\Pi\in L^{r}(0,T ; L^s (\mathbb{R}^3)),$
$$\mathcal{H}^{\delta}(\mathcal{{S}}_{T^{\ast}} )=0,$$
 where     $\delta=\delta(r,s)$        and $\mathcal{{S}}_{T^{\ast}}$ denotes the singular point of the velocity at time $T^{\ast}$.
  To this end, they established new $\varepsilon$-regularity criteria in terms of  $ |u|^{r-2}|\nabla u| $ and further  proved that \be\label{bwsmall}
 \mathcal{P}^{(3-r)}(\mathcal{{S}} )=0, ~\text{for} ~2<r<3, \ee
provided that $|u|^{r-2}|\nabla u|\in L^{1}(0,T ; L^{1} (\mathbb{R}^3))$ (see \cite{[TZ]} for the MHD equaitons).
It should be pointed out that
$|u|^{r-2}|\nabla u|$ often appears in the $L^r$ estimate of the Navier-Stokes equations. Inspired by Barker and Wang's work \cite{[BW]}, the authors
 in \cite{[WW]} study the higher differentiability under the supercritical regularity of the
gradient of the velocity and proved that
 \be\label{wwsmall}\mathcal{{P}}^{(1-2s)}(\mathcal{{S}}  )=0, ~\text{for}~ 0\leq s<\f12,\ee
when $u\in L^{2}(0,T; H^{1+s})$. It should be mentioned that  $\|u\|_{L^{2}(0,T; H^{1+s})}$ often appears in the   $H^s$ estimate of the Navier-Stokes equations.

 It is worth remarking that
 Beirao da Veiga and Yang's work \cite{[BY24]} deduced the higher integrability of vorticity
under the  supercritical assumptions that $\sin\angle (\omega(x,t),\omega(y,t))\leq C|x-y|^{\beta}$ for $ \beta<1/2$ to consider the energy balance law of weak solutions to the Navier-Stokes equations.
Very recently, Popkin \cite{[Popkin]} proved  higher integrability from supercritical anisotropic assumptions
on the pressure and extended  the Barker and Wang's Hausdorff dimension reduction
results to the anisotropic setting. In addition, Popkin deduced the
higher
 differentiability of solutions to the Navier-Stokes equations with geometric supercritical regularity conditions originated from \cite{[CC]}.
In the spirit of works \cite{[BY24],[WW],[Barker]},
to establish energy equality criteria  in terms of pressure and its gradient, the authors in \cite{[WYY]} derived  the $L^{p}$ bound of solutions for the incompressible Navier-Stokes equations under the
the  supercritical assumptions of the pressure and the gradient of the
 pressure.
The objective of this paper is to extend the works in \cite{[BY24],[WW],[Barker],[WYY],[Popkin]}.
The first result is to present higher regularity such as  $L^{r(p,q)}$ and $H^{s(p,q)}$
estimate of   solutions to the Navier-Stokes equations under the supercritical regularity of the velocity and the
gradient of the velocity.
\begin{theorem}\label{the1.0}
Suppose that $T^*$ is the first blow up time of
weak solution $u$ to the Navier-Stokes equations on $ \mathbb{R}^3\times (0,T^{\ast})$. Assume that $u\in L^p(0,T^{\ast};L^q(\mathbb{R}^3))$ with $1<2/p+3/q$. Then,\\
  (1) $u\in L^\infty(0,T^{\ast};L^r(\mathbb{R}^3))$ and $    |\nabla u|^{2} |u|^{r-2}\in L^1(0,T^{\ast};L^1(\mathbb{R}^3))$ with $r>2$, where
  \be\label{the1.1equ:r}r=\left\{\ba
&1+p\left(1-\frac3q\right),&~~p\ge q,~~\frac1p+\frac3q<1; \\
&q\left(1-\frac2p\right),&~~p<q, ~~\frac2p+\frac2q<1.
\ea\right.\ee
(2) $u\in L^\infty(0,T^{\ast};H^s(\mathbb{R}^3))$ and $u    \in L^2(0,T^{\ast};H^{s+1}(\mathbb{R}^3))$ with $s>0$, where
 \be\label{the1.1equ:r2}s=\left\{\ba
&\frac{1}{2}\B[p(1-\f3q)-1\B],&~~p\ge q,~~\frac1p+\frac3q<1; \\
&\frac{1}{2}\B[q(1-\f2p)-2\B],&~~p<q,~~ \frac2p+\frac2q<1.
\ea\right.\ee
 	\end{theorem}

 \begin{theorem}\label{the2.0}
Suppose that $T^*$ is the first blow up time of
weak solution $u$ to the Navier-Stokes equations on $ \mathbb{R}^3\times (0,T^{\ast})$. Assume that $\nabla u\in L^p(0,T^{\ast};L^q(\mathbb{R}^3))$ with $2<2/p+3/q$. Then,\\
  (1) $u\in L^\infty(0,T^{\ast};L^r(\mathbb{R}^3))$ and $    |\nabla u|^{2} |u|^{r-2}\in L^1(0,T^{\ast};L^1(\mathbb{R}^3))$ with $r>2$, where
  \be\label{the2eqtiu:r}r=\left\{\ba
&\frac{3q(p-1)}{3p-q(p-1)},&p(3-q)\le2q,~~\f1p+\f{6}{5q}<1; \\
&1+p\left(2-\frac3q\right),&p(3-q)>2q, ~~\f1p+\f3q<2.
\ea\right.\ee
(2) $u\in L^\infty(0,T^{\ast};H^s(\mathbb{R}^3))$ and $u    \in L^2(0,T^{\ast};H^{s+1}(\mathbb{R}^3))$ with $s>0$, where
 \be\label{2the2eqtiu:r}s=\left\{\ba
&\frac52-\frac{3p}{q(p-1)},&1<p\le3,~~\f1p+\f{6}{5q}<1; \\
&p\left(1-\frac3{2q}\right)-\frac12,&p>3,~~ \f1p+\f3q<2.
\ea\right.\ee
 	\end{theorem}

Our second result is to formulate the higher integrability  $L^{r(p,q)}$
 of   solutions of the Navier-Stokes equations under the supercritical regularity of the pressure and  the
gradient of the pressure.

  \begin{theorem}\label{the3.0}
Suppose that $T^*$ is the first blow up time of
weak solution $u$ to the Navier-Stokes equations on $ \mathbb{R}^3\times (0,T^{\ast})$. Assume that $\Pi\in L^p(0,T;L^q(\mathbb{R}^3))$ with $2<2/p+3/q$. Then,\\
   $u\in L^\infty(0,T;L^r(\mathbb{R}^3))$ and $    |\nabla u|^{2} |u|^{r-2}\in L^1(0,T;L^1(\mathbb{R}^3))$ with $r>2$, where
  \be\label{the3.0equ:r}r=\left\{\ba
&\frac3{2/p+3/q-1},~~
   p\geq2,~~ q\geq\frac{3p}{p+1}, \f1p+\f3q<2; \\
&1+2p-\frac{3p}{q},~~
  p\geq2,~~ q<\frac{3p}{p+1}, \f1p+\f3q<2;\\
&2q\left(1-\frac1p\right),~
  1<p<2, \f1p+\f1q<1.
\ea\right.\ee
 	\end{theorem}
 \begin{theorem}\label{the4.0}
Suppose that $T^*$ is the first blow up time of
weak solution $u$ to the Navier-Stokes equations on $ \mathbb{R}^3\times (0,T^{\ast})$. Assume that $\nabla \Pi\in L^p(0,T^{\ast};L^q(\mathbb{R}^3))$ with $2<2/p+3/q$. Then,\\
   $u\in L^\infty(0,T^{\ast};L^r(\mathbb{R}^3))$ and $    |\nabla u|^{2} |u|^{r-2}\in L^1(0,T^{\ast};L^1(\mathbb{R}^3))$ with $r>2$, where
  \be\label{equ:r}r=\left\{\ba
&\frac{3pq}{2q+3p-2pq},~~
  q\ge\frac{3p}{2p+1},~~\f2p+\f{3}{ q}<7/2; \\
&1+3p-\frac{3p}{q},
 ~~ q<\frac{3p}{2p+1}, ~~\f{1}{3p}+\f1q<1.
\ea\right.\ee
 	\end{theorem}
 Note that the pressure equation $$\nabla \Pi=-\text{div}\text{div}(u\otimes u)$$ and Calder\'on-Zygmund theorem
 ensure that
 $$
 \|\Pi\|_{L^p(0,T;L^q(\mathbb{R}^3))} \leq C\|u\|^{2}_{L^{2p}(0,T;L^{2q}(\mathbb{R}^3))}.
 $$
 However, it is worth pointing out that \eqref{equ:r} in Theorem \ref{the1.0} is not a consequence of Theorem \ref{the3.0}. Indeed, let $r_1$ and $r_3$ be defined in \eqref{equ:r} and \eqref{the3.0equ:r}, respectively. It is straightforward to show that  $r_1>r_3$ in
 Region III in Figure \ref{fig:comparison-velocity-r}.
 Next, we would like to summarize the   higher integrability  $L^{r(p,q)}$
 of   solutions to the Navier-Stokes equations under the supercritical regularity of the pressure
 $\Pi\in L^p(0,T;L^q(\mathbb{R}^3))$  via the following Table \ref{table1} and  Figure \ref{fig2:pressure-r}.
 \renewcommand{\arraystretch}{2}
  \begin{table}[H] \centering
 \begin{tabular}{|c|c|c| c| }

  \hline
  \makecell[c]{Type } &    \makecell[c]{$r$ in Wang-Barker  } 	&  \makecell[c]{ $r$ in   \cite{[WYY]} } &  \makecell[c]{$r$ in Theorem \ref{the3.0}   } 	\\ \hline
$q\geq\frac{3p}{p+1}, \f1p+\f3q<2$&	 $< $  & 	 \makecell[c]{ =} &  $\frac3{2/p+3/q-1} $\\ \hline
$q<\frac{3p}{p+1}, \f1p+\f3q<2$&	 $ <$   &    --- & $1+2p-\frac{3p}{q}$  \\ \hline
$ 1<p<2, \f1p+\f1q<1$&	 \makecell[c]{$=$   } &	    	 ---  & $2q\left(1-\frac1p\right)$  \\ \hline
  \end{tabular}
 \caption{ Comparison of the results in Theorem \ref{the3.0}, \cite{[BW]} and \cite{[WYY]}}\label{table1}
  \end{table}

 The  higher integrability  $L^{r(p,q)}$
 of   solutions of the Navier-Stokes equations under the supercritical regularity of  the gradient of pressure
 $\Pi\in L^p(0,T;L^q(\mathbb{R}^3))$ is summarized via the following Table \ref{table2} and  Figure  \ref{fig3}.
 \renewcommand{\arraystretch}{2}
  \begin{table}[H] \centering
 \begin{tabular}{|c|c|c| c| }

  \hline
  \makecell[c]{Type } &    \makecell[c]{$r$ in Wang-Barker  } 	&  \makecell[c]{ $r$ in   \cite{[WYY]} } &  \makecell[c]{$r$ in Theorem \ref{the3.0}   } 	\\ \hline
$q\geq\frac{3p}{p+1}, \f1p+\f3q<2$&	 $< $  & 	 \makecell[c]{ =} &  $\frac3{2/p+3/q-1} $\\ \hline
$q<\frac{3p}{p+1}, \f1p+\f3q<2$&	 $ <$   &    --- & $1+2p-\frac{3p}{q}$  \\ \hline
$ 1<p<2, \f1p+\f1q<1$&	 \makecell[c]{$=$   } &	    	 ---  & $2q\left(1-\frac1p\right)$  \\ \hline
  \end{tabular}
 \caption{ Comparison of the results in Theorem \ref{the3.0}, \cite{[BW]} and \cite{[WYY]}}\label{table2}
  \end{table}

 \renewcommand{\arraystretch}{2}
  \begin{table}[H] \centering
 \begin{tabular}{|c| c| c| }

  \hline
  \makecell[c]{Type } &     \makecell[c]{ $r$ in  \cite{[WYY]}  } &  \makecell[c]{$r$ in Theorem   \ref{the4.0}  } 	\\ \hline
$q\ge\frac{3p}{2p+1},~~\f2p+\f{3}{ q}<7/2$&	  	 \makecell[c]{ =} &  $\frac{3pq}{2q+3p-2pq}$\\ \hline
$q<\frac{3p}{2p+1}, ~~\f{1}{3p}+\f1q<1$&	      --- & $1+3p-\frac{3p}{q}$  \\ \hline
  \end{tabular}
 \caption{ Comparison of the results in Theorem \ref{the4.0} and \cite{[WYY]} }\label{table3}
  \end{table}
We refer the reader to Figure \ref{fig:comparison-velocity-r}-\ref{fig:m-grad-u}  for the contribution of Theorem \ref{the1.0}-\ref{the4.0}.
    As an application of the above higher integrability  and differentiability under the supercritical regularity, we deduce from \eqref{bwsmall} and \eqref{wwsmall} that
 \begin{coro}\label{coro1.5}
 Assume that $\nabla u\in L^p(0,T;L^q(\mathbb{R}^3))$ with $2<2/p+3/q$. Then there holds
   $$\mathcal{H}^{m}(\mathcal{{S}} _{T^{\ast}})=0,$$ where
 \be\label{coro1.5eqtiu:r}m=   \left\{\ba
& \frac{6p}{q(p-1)}-4,&1<p\le3,~~\f1p+\f{6}{5q}<1; \\
&2-2p\left(1-\frac3{2q}\right) ,&p>3,~~ \f1p+\f3q<2.
\ea\right.\ee
 \end{coro}
 Robinson and  Sadowski  \cite{[RS]} showed that
 \be
 \mathcal{P}^{p(\f{2}{p}+\f{  3}{q}-2)}(\mathcal{{S}} )=0,\ee
 provided that $\nabla u\in L^{q}(0,T;L^{p}(\mathbb{R}^{3}))$ for $2\leq\f{2}{p}+\f{  3}{q} \leq \f52$ with $2< q\leq p<\infty$. Robinson and Sadowski also mentioned a question that one would like to relax the condition $q\geq p$. Continued with their work \cite{[WW]}, we here address this question and partially answer Robinson and Sadowski's question.
See Figure \ref{fig:m-grad-u} for the comparison of Hausdorff dimension of spatial singular set in Corollary \ref{coro1.5}, Robinson-Sadowski \cite{[RS]} and   \cite{[WW]} under the supercritical regularity of the gradient of the velocity.
  \begin{coro}\label{coro1.6}
 Assume that $\Pi\in L^p(0,T^{\ast};L^q(\mathbb{R}^3))$ with $3<2/p+3/q$. Then, we have
   $$\mathcal{H}^{m}(\mathcal{{S}} _{T^{\ast}})=0,$$ where
 \be\label{coro1.6eqtiu:r}m=   \left\{\ba
&3-\frac3{2/p+3/q-1},~~
   p\geq2,~~ q\geq\frac{3p}{p+1}, \f1p+\f3q<2; \\
&2- 2p+\frac{3p}{q},~~
  p\geq2,~~ q<\frac{3p}{p+1}, \f1p+\f3q<2;\\
&3-2q\left(1-\frac1p\right),~
  1<p<2, \f1p+\f1q<1.
\ea\right.\ee
 \end{coro}
We present comparison between the corresponding result in \cite{[BW]}  and  in Corollary \ref{coro1.6} as follows:
 \renewcommand{\arraystretch}{2}
  \begin{table}[H] \centering
 \begin{tabular}{|c|c| c| }

  \hline
  \makecell[c]{Type } &    \makecell[c]{$m$ in Wang-Barker  } 	  &  \makecell[c]{$m$ in Corollary \ref{coro1.6}  } 	\\ \hline
$q\geq\frac{3p}{p+1}, \f1p+\f3q<2$&	  $ <$& 	 $\frac3{2/p+3/q-1} $\\ \hline
$q<\frac{3p}{p+1}, \f1p+\f3q<2$&	 $ <$   &     $1+2p-\frac{3p}{q}$  \\ \hline
$ 1<p<2, \f1p+\f1q<1$&	 \makecell[c]{$=$   } &	    	 $2q\left(1-\frac1p\right)$  \\ \hline
  \end{tabular}
 \caption{ Comparison of the results in Corollary \ref{coro1.6}  and \cite{[BW]}  }\label{table4}
  \end{table}
\begin{coro}\label{coro1.7}
 Assume that $\nabla \Pi\in L^p(0,T;L^q(\mathbb{R}^3))$ with $2<2/p+3/q$. Then we have
   $$\mathcal{H}^{m}(\mathcal{{S}} _{T^{\ast}
      })=0,$$ where
 \be\label{coro1.7eqtiu:r}m=\left\{\ba
&3-\frac{3pq}{2q+3p-2pq},
  q\ge\frac{3p}{2p+1},~~\f2p+\f{3}{ q}<7/2; \\
&2-3p+\frac{3p}{q},
 ~~ q<\frac{3p}{2p+1}, ~~\f{1}{3p}+\f1q<1.
\ea\right.\ee
 \end{coro}
We would like to point out that the borderlines
 $ \frac1p+\frac3q=1,$ $
  \frac2p+\frac2q=1,$    $\f1p+\f{6}{5q}=1,$  $\f1p+\f3q=2$ in Figure \ref{fig:comparison-velocity-r},
   and \ref{fig:m-grad-u} for the velocity and the gradient of the velocity play an important role in the study of energy conservation of weak solutions to the Navier-Stokes equations (see  \cite{[BY],[BY2],[BC],[BCS],[Zhang]}). A natural question  weather the lines $\f1p+\f3q=2$, $\f1p+\f1q=1$ ,  $\f2p+\f{3}{ q}=7/2$ and $ \f{1}{3p}+\f1q=1$ in Figures \ref{fig2:pressure-r}   and    \ref{fig3} are critical for the 
energy conservation of weak solutions via the pressure and the  gradient of the pressure.
In a forthcoming paper \cite{[WWY]}, we will address this question.

\begin{figure}[p]
\centering
\begin{minipage}[t]{\FigureColumnWidth}
\vspace{0pt}\centering
\begingroup
\pgfmathsetmacro{\ThisFigureScale}{\AllTikzScale*\pgfkeysvalueof{/nsfigure/scale/1}}
\resizebox{\ThisFigureScale\linewidth}{!}{%
\begin{tikzpicture}[y=2.064516129032cm,font=\small,>=stealth,
  edge/.style={line width=.75pt},
  split/.style={dashed,line width=.6pt},
  note/.style={align=center,fill=white,inner sep=2pt},
  region/.style={fill=white,inner sep=1pt,font=\normalsize},
  leader/.style={->,line width=.55pt}]
  \renewcommand{\arraystretch}{1} 
  \path[use as bounding box] (-.9,-1.05) rectangle (13.5,9.1);
  \begin{scope}[x=32cm,y=32cm]

  \draw[->,line width=.65pt] (0,0)--(.39,0) node[right] {$1/q$};
  \draw[->,line width=.65pt] (0,0)--(0,.56) node[left] {$1/p$};
  \node[below left] at (0,0) {$0$};
  \foreach \x/\lab in {{1/6}/{\frac16},{1/5}/{\frac15},{1/4}/{\frac14},{1/3}/{\frac13}}{
    \draw (\x,0)--(\x,-.005); \node[below] at (\x,-.005) {$\lab$};}
  \foreach \y/\lab in {{1/6}/{\frac16},{1/5}/{\frac15},{1/4}/{\frac14},{1/2}/{\frac12}}{
    \draw (0,\y)--(-.0028,\y); \node[left] at (-.0028,\y) {$\lab$};}
  \draw[edge] (0,1/2)--(1/4,1/4)--(1/3,0)--cycle;
  \path (0,1/2)--(1/4,1/4)
    node[pos=.36,above=2pt,sloped,fill=white,inner sep=1pt] {$\frac2p+\frac2q=1$};
  \path (0,1/2)--(1/3,0)
    node[pos=.40,below=2pt,sloped,fill=white,inner sep=1pt] {$\frac2p+\frac3q=1$};
  \path (1/4,1/4)--(1/3,0)
    node[pos=.48,above=2pt,sloped,fill=white,inner sep=1pt] {$\frac1p+\frac3q=1$};
  \foreach \x/\y in {0/{1/2},{1/4}/{1/4},{1/3}/0}{
    \draw[fill=white,line width=.6pt] (\x,\y) circle[radius=1.6pt];}

  \draw[split] (1/6,1/4)--(1/4,1/4)
    node[pos=.31,above=2pt,fill=white,inner sep=.7pt,font=\footnotesize] {$p=4$};
  \draw[split] (2/9,1/6)--(1/4,1/4)
    node[pos=.40,below=2pt,sloped,fill=white,inner sep=.7pt,font=\footnotesize] {$\frac3q-\frac1p=\frac12$};
  \draw[densely dotted,line width=.6pt] (1/5,1/5)--(1/4,1/4)
    node[pos=.70,above=1pt,sloped,fill=white,inner sep=.5pt,font=\footnotesize] {$p=q$};
  \foreach \x/\y in {{1/6}/{1/4},{2/9}/{1/6}}{
    \draw[fill=white,line width=.6pt] (\x,\y) circle[radius=1.6pt];}
  \node[region] (I) at (.11,.36) {I};
  \node[region] (II) at (.278,.13) {II};
  \node[region] (III) at (.196,.231) {III};
  \node[note] at (.235,.535)
    {$M:=\max\{r_1(p,q),\,r_3(p/2,q/2)\}$};
  \node[note] (fI) at (.255,.44)
    {$\displaystyle M=q\!\left(1-\frac2p\right)$\\[4pt]
     $r_1=r_3(p/2,q/2)$};
  \node[note] (fII) at (.325,.34)
    {$\displaystyle M=1+p\!\left(1-\frac3q\right)$\\[4pt]
     $r_1=r_3(p/2,q/2)$};
  \node[note] (fIII) at (.100,.115)
    {$\displaystyle M=\begin{cases}
       1+p(1-3/q),&p\ge q,\\[3pt]
       q(1-2/p),&p<q.
       \end{cases}$\\[5pt]
     $r_1>r_3(p/2,q/2)$\quad (interior)};
  \draw[leader] (fI.west)--(I.north);
  \draw[leader] (fII.south)--(II.north);
  \draw[leader] (fIII.north east)--(III.south);

  \end{scope}
\end{tikzpicture}
}
\endgroup
\footnotesize\setlength{\abovecaptionskip}{5pt}
\caption{Comparison between Theorems~\ref{the1.0} involving the velocity and~\ref{the3.0} involving the pressure
}
\label{fig:comparison-velocity-r}
\end{minipage}\hfill
\begin{minipage}[t]{\FigureColumnWidth}
\vspace{0pt}\centering
\begingroup
\pgfmathsetmacro{\ThisFigureScale}{\AllTikzScale*\pgfkeysvalueof{/nsfigure/scale/2}}
\resizebox{\ThisFigureScale\linewidth}{!}{%
\begin{tikzpicture}[y=2.175cm,font=\small,>=stealth,
  edge/.style={line width=.75pt},
  split/.style={dashed,line width=.6pt},
  note/.style={align=center,fill=white,inner sep=2pt},
  region/.style={fill=white,inner sep=1pt,font=\normalsize},
  leader/.style={->,line width=.55pt}]
  \renewcommand{\arraystretch}{1} 
  \path[use as bounding box] (-.9,-1.05) rectangle (13.5,9.1);
  \begin{scope}[x=17.4cm,y=17.4cm]

  \begin{scope}
    \clip (1/3,1/2)--(1/2,1/2)--(4/9,1/3)--cycle;
    \foreach \offset in {-.05,-.0325,...,.49}
      \draw[black!70,line width=.5pt] (\offset,0)--({\offset+.35},.8);
  \end{scope}
  \draw[->,line width=.65pt] (0,0)--(.73,0) node[right] {$1/q$};
  \draw[->,line width=.65pt] (0,0)--(0,1.09) node[left] {$1/p$};
  \node[below left] at (0,0) {$0$};
  \foreach \x/\lab in {{1/6}/{\frac16},{1/3}/{\frac13},{1/2}/{\frac12},{2/3}/{\frac23}}{
    \draw (\x,0)--(\x,-.01); \node[below] at (\x,-.01) {$\lab$};}
  \foreach \y/\lab in {{1/3}/{\frac13},{1/2}/{\frac12},{2/3}/{\frac23},1/1}{
    \draw (0,\y)--(-.005,\y); \node[left] at (-.005,\y) {$\lab$};}
  \draw[edge] (0,1)--(1/2,1/2)--(2/3,0)--cycle;
  \draw[split] (1/3,1/2)--(1/2,1/2)--(4/9,1/3);
  \path (0,1)--(2/3,0)
    node[pos=.32,below=2pt,sloped,fill=white,inner sep=1pt] {$\frac2p+\frac3q=2$};
  \path (0,1)--(1/2,1/2)
    node[pos=.36,above=2pt,sloped,fill=white,inner sep=1pt] {$\frac1p+\frac1q=1$};
  \path (1/2,1/2)--(2/3,0)
    node[pos=.62,above=2pt,sloped,fill=white,inner sep=1pt] {$\frac1p+\frac3q=2$};
  \node[note,font=\small] (interface) at (.645,.535) {\(\frac3q-\frac1p=1\)};
  \draw[line width=.4pt] (interface.west)--(.48,.44);
  \path (1/3,1/2)--(1/2,1/2)
    node[pos=.35,above=2pt,fill=white,inner sep=.7pt,font=\footnotesize] {$p=2$};
  \foreach \x/\y in {0/1,{2/3}/0,{1/3}/{1/2},{1/2}/{1/2},{4/9}/{1/3}}{
    \draw[fill=white,line width=.6pt] (\x,\y) circle[radius=1.6pt];}
  \node[region] (I) at (.432,.435) {I};
  \node[region] (II) at (.565,.24) {II};
  \node[region] (III) at (.23,.72) {III};
  \node[note] (fI) at (.20,.37) {$\displaystyle r=\frac3{2/p+3/q-1}$\\[2pt]{\small \(\text{Barker-Wang}~\text{\cite{[BW]}}:\ 2<\rho< r\)}\\[2pt]{\small \cite{[WYY]}:   \(\rho=r\)}};
  \node[note] (fII) at (.29,.13) {$\displaystyle r=1+p\!\left(2-\frac3q\right)$\\[2pt]{\small \(\text{Barker-Wang}~\text{\cite{[BW]}}:\ 2<\rho< r\)} };
  \node[note] (fIII) at (.56,.88) {$\displaystyle r=2q\!\left(1-\frac1p\right)$\\[2pt]{\small \(\text{Barker-Wang}~\text{\cite{[BW]}}:
  \ 2<\rho\le r\)}};
  \draw[leader] (fI.east)--(I.west);
  \draw[leader] (fII.east)--(II.south west);
  \draw[leader] (fIII.west)--(III.north);

  \end{scope}
\end{tikzpicture}
}
\endgroup
\footnotesize\setlength{\abovecaptionskip}{5pt}
\caption{Comparison of the results in Theorem \ref{the3.0}, \cite{[BW]} and \cite{[WYY]} under a pressure assumption   }
\label{fig2:pressure-r}
\end{minipage}
\par\vspace{12pt}
\begin{minipage}[t]{\FigureColumnWidth}
\vspace{0pt}\centering
\begingroup
\pgfmathsetmacro{\ThisFigureScale}{\AllTikzScale*\pgfkeysvalueof{/nsfigure/scale/3}}
\resizebox{\ThisFigureScale\linewidth}{!}{%
\begin{tikzpicture}[y=2.125cm,font=\small,>=stealth,
  edge/.style={line width=.75pt},
  split/.style={dashed,line width=.6pt},
  note/.style={align=center,fill=white,inner sep=2pt},
  region/.style={fill=white,inner sep=1pt,font=\normalsize},
  leader/.style={->,line width=.55pt}]
  \renewcommand{\arraystretch}{1} 
  \path[use as bounding box] (-.9,-1.05) rectangle (13.5,9.1);
  \begin{scope}[x=17cm,y=17cm,xshift=-5.1cm]

  \begin{scope}
    \clip (1/3,1)--(1/2,1)--(5/6,1/2)--(7/9,1/3)--cycle;
    \foreach \offset in {-.16,-.1375,...,1}
      \draw[black!70,line width=.5pt] (\offset,0)--({\offset+.49},1.12);
  \end{scope}
  \draw[->,line width=.65pt] (.30,0)--(1.045,0) node[right] {$1/q$};
  \draw[->,line width=.65pt] (.30,0)--(.30,1.09) node[left] {$1/p$};
  \foreach \x/\lab in {{1/3}/{\frac13},{1/2}/{\frac12},{2/3}/{\frac23},{5/6}/{\frac56},1/1}{
    \draw (\x,0)--(\x,-.01); \node[below] at (\x,-.01) {$\lab$};}
  \foreach \y/\lab in {0/0,{1/4}/{\frac14},{1/2}/{\frac12},{3/4}/{\frac34},1/1}{
    \draw (.30,\y)--(.295,\y); \node[left] at (.295,\y) {$\lab$};}
  \draw[edge] (1/3,1)--(1/2,1)--(5/6,1/2)--(1,0)--cycle;
  \path (1/3,1)--(1,0)
    node[pos=.53,below=2pt,sloped,fill=white,inner sep=1pt] {$\frac2p+\frac3q=3$};
  \path (1/2,1)--(5/6,1/2)
    node[pos=.46,above=2pt,sloped,fill=white,inner sep=1pt] {$\frac2p+\frac3q=\frac72$};
  \path (5/6,1/2)--(1,0)
    node[pos=.56,above=2pt,sloped,fill=white,inner sep=1pt] {$\frac1p+\frac3q=3$};
  \path (1/3,1)--(1/2,1)
    node[midway,above=2pt,fill=white,inner sep=1pt] {$p=1$};
  \draw[split] (7/9,1/3)--(5/6,1/2);
  \node[note,font=\footnotesize] (divider) at (.965,.67) {$\frac3q-\frac1p=2$};
  \draw[line width=.45pt] (divider.south)--(.807,.421);
  \node[region] (I) at (.61,.75) {I};
  \node[region] (II) at (.87,.27) {II};
  \node[note] (fI) at (.487,.425) {$\displaystyle r=\frac{3pq}{2q+3p-2pq}$\\[2pt]{\small \cite{[WYY]}: \(\rho=r\)}};
  \node[note] (fII) at (.62,.14) {$\displaystyle r=1+3p-\frac{3p}{q}$ };
  \draw[leader] (fI.north east)--(I.south);
  \draw[leader] (fII.east)--(II.south west);
  \foreach \x/\y in {1/0,{5/6}/{1/2},{1/2}/1}{
    \draw[fill=white,line width=.6pt] (\x,\y) circle[radius=1.6pt];}

  \foreach \x/\y in {{7/9}/{1/3},{1/3}/1}{
    \fill (\x,\y) circle[radius=1.6pt];}
  \end{scope}
\end{tikzpicture}
}
\endgroup
\footnotesize\setlength{\abovecaptionskip}{5pt}
\caption{Comparison of the results in Theorem \ref{the4.0}, and \cite{[WYY]} under the gradient of  pressure assumption}
\label{fig3}
\end{minipage}\hfill
\begin{minipage}[t]{\FigureColumnWidth}
\vspace{0pt}\centering
\begingroup
\pgfmathsetmacro{\ThisFigureScale}{\AllTikzScale*\pgfkeysvalueof{/nsfigure/scale/4}}
\resizebox{\ThisFigureScale\linewidth}{!}{%
\begin{tikzpicture}[y=2.175cm,font=\normalsize,>=stealth,
  edge/.style={line width=.8pt}, split/.style={dashed,line width=.85pt},
  leader/.style={->,line width=.65pt}, note/.style={align=center,inner sep=1pt},
  line label/.style={sloped,fill=white,inner sep=1pt,font=\small}]
  \path[use as bounding box] (-.9,-1.05) rectangle (13.5,9.1);
  \begin{scope}[x=17.4cm,y=17.4cm]
    \coordinate (A) at (0,1);
    \coordinate (B) at (5/9,1/3);
    \coordinate (C) at (2/3,0);
    \pgfmathsetmacro{\xstar}{(9-sqrt(56))/6}
    \fill[white] (A)--(B)--(C)--cycle;
    \begin{scope}
      \clip (A)--(B)--(C)--cycle;
      \fill[black!38] (\xstar,1/2) rectangle (1,1);
      \fill[black!38] (7/12,0) rectangle (1,1/4);
      \begin{scope}
        \clip (0,0)--(1/2,0)--(1/2,1/2)--cycle;
        \begin{scope}
          \clip (0,1/3) rectangle (1,1);
          \foreach \offset in {-.20,-.1875,...,.60}
            \draw[black!75,line width=.55pt] (\offset,0)--({\offset+.53},1.15);
        \end{scope}
        \begin{scope}
          \clip (0,0) rectangle (1,1/3);
          \foreach \col in {.446,.4565,...,.500}
            \foreach \row in {.258,.279,...,.331}
              \fill[black!85] (\col,\row) circle[radius=1.05pt];
        \end{scope}
      \end{scope}
      \draw[thin] (\xstar,1)--(\xstar,1/2)--(1,1/2);
      \draw[thin] (7/12,0)--(7/12,1/4)--(1,1/4);
      \draw[thin] (0,0)--(1/2,1/2)--(1/2,0);
    \end{scope}
    \draw[->,line width=.65pt] (0,0)--(.725,0) node[right] {\(1/q\)};
    \draw[->,line width=.65pt] (0,0)--(0,1.085) node[left] {\(1/p\)};
    \node[below left] at (0,0) {\(0\)};
    \draw (1/3,0)--(1/3,-.012) node[below] {\(\frac{1}{3}\)};
    \draw (1/2,0)--(1/2,-.012) node[below] {\(\frac{1}{2}\)};
    \draw (2/3,0)--(2/3,-.012) node[below] {\(\frac{2}{3}\)};
    \draw (0,1/3)--(-.005,1/3) node[left] {\(\frac{1}{3}\)};
    \draw (0,1/2)--(-.005,1/2) node[left] {\(\frac{1}{2}\)};
    \draw (0,1)--(-.005,1) node[left] {\(1\)};
    \draw[edge] (A)--(B)--(C)--cycle;
    \draw[split] (4/9,1/3)--(B);
    \path (A)--(B) node[pos=.38,above=2pt,line label] {\(\frac5p+\frac6q=5\)};
    \path (A)--(C) node[pos=.26,below=2pt,line label] {\(\frac2p+\frac3q=2\)};
    \path (B)--(C) node[pos=.45,above=2pt,line label] {\(\frac1p+\frac3q=2\)};
    \node[note] (upper) at (.51,.66) {\(\displaystyle m=\frac{6p}{q(p-1)}-4\)\\[2pt]\(1<p\le3\)};
    \draw[leader] (upper.south west)--(.355,.548);
    \node[note] (lower) at (.23,.17) {\(\displaystyle m=2-2p+\frac{3p}{q}\)\\[2pt]\(p>3\)};
    \draw[leader] (lower.east)--(.557,.205);
    \node[anchor=west,font=\small] at (.55,.41) {\(p=3\)};
    \draw[thin] (.55,.395)--(.529,1/3);
    \foreach \pt in {A,B,C}{\draw[fill=white] (\pt) circle[radius=1.6pt];}
  \end{scope}
  \begin{scope}[shift={(5.35,8.50)},y=1cm]
    \filldraw[fill=black!38,line width=.55pt] (0,-.14) rectangle (.55,.14);
    \node[anchor=west,inner sep=0pt,font=\normalsize] at (.71,0) {\cite{[WW]}: same \(m\)};
    \begin{scope}[yshift=-.55cm]
      \begin{scope}
        \clip (0,-.14) rectangle (.55,.14);
        \foreach \start in {-.40,-.18,.04,.26,.48}
          \draw[black!75,line width=.55pt] (\start,-.16)--++(.32,.32);
      \end{scope}
      \draw[line width=.55pt] (0,-.14) rectangle (.55,.14);
      \node[anchor=west,inner sep=0pt,font=\normalsize] at (.71,0) {Robinson--Sadowski~ \cite{[RS]}:  smaller \(m\) (\(p<3\))};
    \end{scope}
    \begin{scope}[yshift=-1.10cm]
      \foreach \col in {.09,.27,.45}
        \foreach \row in {-.08,.08}
          \fill[black!85] (\col,\row) circle[radius=1.05pt];
      \draw[line width=.55pt] (0,-.14) rectangle (.55,.14);
      \node[anchor=west,inner sep=0pt,font=\normalsize] at (.71,0) {Robinson--Sadowski~ \cite{[RS]}: same \(m\) (\(p\ge3\))};
    \end{scope}
    \draw[line width=.55pt] (0,-1.79) rectangle (.55,-1.51);
    \node[anchor=west,inner sep=0pt,font=\normalsize] at (.71,-1.65) {Corollary \ref{coro1.5}};
  \end{scope}
\end{tikzpicture}}
\endgroup
\footnotesize\setlength{\abovecaptionskip}{5pt}
\caption{  Comparison of Hausdorff dimension of spatial singular set in Corollary \ref{coro1.5}, Robinson-Sadowski \cite{[RS]} and   \cite{[WW]} under the    gradient of the velocity}
\label{fig:m-grad-u}
\end{minipage}
\end{figure}

\begin{figure}[!t]
\centering
\begin{minipage}[t]{\FigureColumnWidth}
\vspace{0pt}\centering
\begingroup
\pgfmathsetmacro{\ThisFigureScale}{\AllTikzScale*\pgfkeysvalueof{/nsfigure/scale/5}}
\resizebox{\ThisFigureScale\linewidth}{!}{%
\begin{tikzpicture}[y=2.175cm,font=\normalsize,>=stealth,
  edge/.style={line width=.8pt}, split/.style={dashed,line width=.85pt},
  leader/.style={->,line width=.65pt}, note/.style={align=center,inner sep=1pt},
  line label/.style={sloped,fill=white,inner sep=1pt,font=\small}]
  \path[use as bounding box] (-.9,-1.05) rectangle (13.5,9.1);
  \begin{scope}[x=17.4cm,y=17.4cm]
    \coordinate (A) at (0,1);
    \coordinate (B) at (1/2,1/2);
    \coordinate (C) at (2/3,0);
    \coordinate (D) at (1/3,1/2);
    \coordinate (E) at (4/9,1/3);
    \fill[black!32] (A)--(B)--(D)--cycle;
    \fill[white] (D)--(B)--(E)--cycle;
    \fill[white] (E)--(B)--(C)--cycle;
    \draw[->,line width=.65pt] (0,0)--(.725,0) node[right] {\(1/q\)};
    \draw[->,line width=.65pt] (0,0)--(0,1.085) node[left] {\(1/p\)};
    \node[below left] at (0,0) {\(0\)};
    \draw (1/3,0)--(1/3,-.012) node[below] {\(\frac{1}{3}\)};
    \draw (1/2,0)--(1/2,-.012) node[below] {\(\frac{1}{2}\)};
    \draw (2/3,0)--(2/3,-.012) node[below] {\(\frac{2}{3}\)};
    \draw (0,1/3)--(-.005,1/3) node[left] {\(\frac{1}{3}\)};
    \draw (0,1/2)--(-.005,1/2) node[left] {\(\frac{1}{2}\)};
    \draw (0,1)--(-.005,1) node[left] {\(1\)};
    \draw[edge] (A)--(B)--(C)--cycle;
    \draw[split] (D)--(B)--(E);
    \path (A)--(B) node[pos=.41,above=3pt,line label] {\(\frac1p+\frac1q=1\)};
    \path (A)--(C) node[pos=.24,below=2pt,line label] {\(\frac2p+\frac3q=2\)};
    \path (B)--(C) node[pos=.48,above=2pt,line label] {\(\frac1p+\frac3q=2\)};
    \node[note] (top) at (.47,.865) {\(\displaystyle m_{\rm III}=3-2q+\frac{2q}{p}\)\\[2pt]{\small \(\text{Barker-Wang}~ \text{\cite{[BW]}}:\ d=m \)}};
    \draw[leader] (top.south west)--(.29,.625);
    \node[note] (middle) at (.173,.36) {\(\displaystyle m_{\rm I}=3-\frac{3}{2/p+3/q-1}\)\\[2pt]{\small \(\text{Barker-Wang} ~\text{\cite{[BW]}}:\ m<d \)} };
    \draw[leader] (middle.east)--(.415,.453);
    \node[note] (bottom) at (.33,.135) {\(\displaystyle m_{\rm II}=2-2p+\frac{3p}{q}\)\\[2pt]{\small \(\text{Barker-Wang} ~\text{\cite{[BW]}}:\ d >m \)} };
    \draw[leader] (bottom.east)--(.538,.266);
    \foreach \pt in {A,B,C}{\draw[fill=white] (\pt) circle[radius=1.6pt];}
  \end{scope}
\end{tikzpicture}}
\endgroup
\footnotesize\setlength{\abovecaptionskip}{5pt}
\caption{ Comparison of Hausdorff dimension of spatial singular set in Corollary \ref{coro1.6}, and Barker-Wang \cite{[BW]}}
\label{fig:m-pressure}
\end{minipage}\hfill
\begin{minipage}[t]{\FigureColumnWidth}
\vspace{0pt}\centering
\begingroup
\pgfmathsetmacro{\ThisFigureScale}{\AllTikzScale*\pgfkeysvalueof{/nsfigure/scale/6}}
\resizebox{\ThisFigureScale\linewidth}{!}{%
\begin{tikzpicture}[y=2.125cm,font=\normalsize,>=stealth,
  edge/.style={line width=.8pt}, split/.style={dashed,line width=.85pt},
  leader/.style={->,line width=.65pt}, note/.style={align=center,inner sep=1pt},
  line label/.style={sloped,fill=white,inner sep=1pt,font=\small}]
  \path[use as bounding box] (-.9,-1.05) rectangle (13.5,9.1);
  \begin{scope}[x=17cm,y=17cm,xshift=-5.1cm]
    \coordinate (A) at (1/3,1);
    \coordinate (B) at (1/2,1);
    \coordinate (C) at (5/6,1/2);
    \coordinate (D) at (1,0);
    \coordinate (E) at (7/9,1/3);
    \fill[black!19] (E)--(C)--(D)--cycle;
    \draw[->,line width=.65pt] (.30,0)--(1.045,0) node[right] {\(1/q\)};
    \draw[->,line width=.65pt] (.30,0)--(.30,1.09) node[left] {\(1/p\)};
    \foreach \tick/\lab in {{1/3}/{\frac13},{1/2}/{\frac12},{2/3}/{\frac23},{7/9}/{\frac79},{5/6}/{\frac56},1/1}{
      \draw (\tick,0)--(\tick,-.01) node[below] {\(\lab\)};}
    \foreach \tick/\lab in {0/0,{1/3}/{\frac13},{1/2}/{\frac12},1/1}{
      \draw (.30,\tick)--(.295,\tick) node[left] {\(\lab\)};}
    \draw[edge] (A)--(B)--(C)--(D)--cycle;
    \draw[split] (E)--(C);
    \path (A)--(B) node[midway,above=2pt,line label] {\(p=1\)};
    \path (B)--(C) node[pos=.43,above=2pt,line label] {\(\frac2p+\frac3q=\frac72\)};
    \path (A)--(D) node[pos=.24,below=2pt,line label] {\(\frac2p+\frac3q=3\)};
    \path (C)--(D) node[pos=.65,above=2pt,line label] {\(\frac1p+\frac3q=3\)};
    \node[note,font=\small] (divider) at (.965,.55) {\(\frac3q-\frac1p=2\)};
    \draw[line width=.5pt] (divider.west)--(.810,.43);
    \node[note] (first) at (.49,.37) {\(\displaystyle m_{\rm I}=3-\frac{3pq}{2q+3p-2pq}\)};
    \draw[leader] (first.north east)--(.635,.65);
    \node[note] (second) at (.64,.105) {\(\displaystyle m_{\rm II}=2-3p+\frac{3p}{q}\)};
    \draw[leader] (second.east)--(.865,.28);
    \foreach \pt in {A,B,C,D,E}{\draw[fill=white] (\pt) circle[radius=1.6pt];}
  \end{scope}
\end{tikzpicture}}
\endgroup
\footnotesize\setlength{\abovecaptionskip}{5pt}
\caption{Hausdorff dimension of spatial singular set in Corollary \ref{coro1.7}  under the    gradient of the pressure}
\label{fig:m-grad-pressure}
\end{minipage}
\end{figure}

The remainder of this paper is organized as follows. In  Section
\ref{sec2}, we present the notations and preliminaries.
Section \ref{sec3}  is devoted  to
 the quantitative higher
  integrability
and differentiability of solutions to the Navier-Stokes equations under the supercritical regularity of the velocity and the gradient of the velocity.
In Section \ref{sec4}, we deduce
higher
  integrability  of solutions to the Navier-Stokes equations under the supercritical regularity of the pressure and the gradient of the pressure.
 \section{ Preliminaries}\label{sec2}

\setcounter{section}{2}\setcounter{equation}{0}
 First, we introduce some notations used in this paper.
 For $p\in [1,\,\infty]$, the notation $L^{p}(0,\,T;X)$ stands for the set of measurable functions on the interval $(0,\,T)$ with values in $X$ and $\|f(\cdot,t)\|_{X}$ belonging to $L^{p}(0,\,T)$.
   We shall denote by $\langle f,\,g\rangle$ the $L^{2}$ inner product of $f$ and $g$.
 The classical Sobolev norm $\|\cdot\|_{H^{s}}$  is defined as   $\|f\|^{2} _{{H}^{s}}= \int_{\mathbb{R}^{3}} (1+|\xi|)^{2s}|\hat{f}(\xi)|^{2}d\xi$, $s\in \mathbb{R}$.
  We denote by  $ \dot{H}^{s}$ homogenous Sobolev spaces with the norm $\|f\|^{2} _{\dot{H}^{s}}= \int_{\mathbb{R}^{3}} |\xi|^{2s}|\hat{f}(\xi)|^{2}d\xi$. Throughout this paper, we will use the summation convention on repeated indices. $C$ will denote positive absolute constants which may be different from line to line unless otherwise stated in this paper.


 Let $\beta>0$, $\delta>0$,  and $\Omega\times I$ can be covered by the \wred{union of series of} parabolic balls $Q(r)$ with radius $r_{j}$ less than $\delta$ for $j\in \mathbb{N}$. Define
$$
\mathcal{P}^{\beta}_{\delta}(\Omega\times I)= \inf\B\{\sum r_{j}^{\beta}~\B|~ \Omega\times I\subseteq \cup Q(r_j),~r_{j}<\delta,~j \in \mathbb{N}\B\}
$$
and $\mathcal{P}^{\beta}(\Omega\times I)=\lim_{\delta\rightarrow0}\mathcal{P}^{\beta}_{\delta}(\Omega\times I)$. If there is $\beta_{0}$ such that  $\mathcal{P}^{\beta}(\Omega\times I)=\infty$  if $\beta<\beta_{0}$ and \ $\mathcal{P}^{\beta}(\Omega\times I)=0$  if $\beta>\beta_{0}$, then $\beta_{0}$ is called as the parabolic Hausdorff dimension and $\mathcal{P}^{\beta}(\Omega\times I)$ is the parabolic Hausdorff measure. Likewise, we can define Hausdorff measure $\mathcal{H}^{\beta}(\Omega )$.

Next, we recall the Leibniz rule for fractional derivatives and product estimates for the fractional Laplacian.
\begin{lemma}(\cite{[KP1]})
Let $\alpha>0$, $p\in(1,\infty)$ and $p_{i}\in(1,\infty)$, $i=1,2,3,4.$  Then there
exists a positive constant $C$ such that
\be\label{KPC}
\|\Lambda^{\alpha}(fg)-f\Lambda^{\alpha}g\|_{L^{p}}\leq C(\|\nabla f\|_{L^{p_{1}}}\|\Lambda^{\alpha-1}g\|_{L^{p_{2}}}+
\|  \Lambda^{\alpha}f\|_{L^{p_{3}}}\|g\|_{L^{p_{4}}})
\ee
and
\be\label{KPI}
\|\Lambda^{\alpha}(fg)\|_{L^{p}}\leq C
(\|\Lambda^{\alpha}f\|_{L^{p_{1}}}\|g\|_{L^{p_{2}}}+
\|f\|_{L^{p_{3}}}\|\Lambda^{\alpha}g\|_{L^{p_{4}}}),
\ee
where $\f1p=\frac{1}{p_{1}}+\frac{1}{p_{2}}=\frac{1}{p_{3}}+\frac{1}{p_{4}}$.
\end{lemma}
Finally, the Sobolev embedding yields that
 \be\label{lpbcy}\|   u \| _{L^{3 r}(\mathbb{R}^{3})}\leq C\|   \nabla|u|^{\f{r}{2}} \|^{\f2p}_{L^{2}(\mathbb{R}^{3})}.\ee
\section{Integrability
and differentiability  of solutions to the Navier-Stokes equations}\label{sec3}
\subsection{The supercritical regularity of the velocity}
\begin{proof}[Proof of Theorem \ref{the1.0}]
(1) \underline{$L^r$ estimation.}\\
Multiplying the  Navier-Stokes equations \eqref{NS} by $ru|u|^{r-2 }$ and integrating over $\mathbb{R}^3$, we infer that
\be\label{3.9}\ba
&\f{d}{dt}\int_{\mathbb{R}^{3}}|u|^{r}dx-r\int_{\mathbb{R}^3} \Delta u\cdot u|u|^{r-2}dx+ r\int_{\mathbb{R}^3} u\cdot \nabla u\cdot u|u|^{r-2} dx\\
& +r\int_{\mathbb{R}^3} \nabla \Pi\cdot u|u|^{r-2} dx=0.
\ea\ee
For the second term on the left-hand side of \eqref{3.1}, owing to the integration by parts, we infer that
$$\ba
r\int_{\mathbb{R}^{3}}-\Delta u \cdot u|u|^{r-2} dx=&
r\int_{\mathbb{R}^{3}}|\nabla u|^{2} |u|^{r-2} dx+ r(r-2)\int_{\mathbb{R}^{3}}|\nabla |u| |^{2} |u|^{r-2} dx\\=&
r\int_{\mathbb{R}^{3}}|\nabla u|^{2} |u|^{r-2} dx+ \f{4(r-2)}{r}\int_{\mathbb{R}^{3}}|\nabla |u|^{\f{r}{2}}|^{2} dx,\ea$$
which yields that\be\ba\label{3.10u4.8}
\f{d}{dt}\int_{\mathbb{R}^{3}}|u|^{r}dx
+r\int_{\mathbb{R}^{3}}|\nabla u|^{2} |u|^{r-2} dx+ \f{4(r-2)}{r}\int_{\mathbb{R}^{3}}|\nabla |u|^{\f{r}{2}}|^{2} dx
=-r\int_{\mathbb{R}^3} \nabla \Pi\cdot u|u|^{r-2} dx
\ea\ee
Owing to the H\"older inequality, we arrive at
\be\ba\label{u3.11}
 \B|\int_{\mathbb{R}^3}|\Pi|\,|u|^{(r-2)/2}|\nabla(|u|^{r/2})|d x  \B|
\leq&\| \Pi \| _{L^{(r+2)/2}(\mathbb{R}^{3})}\||u|^{(r-2)/2}\|_{L^{\f{2(r+2)}{r-2 }}(\mathbb{R}^{3})} \|   \nabla(|u|^{r/2})\| _{L^2(\mathbb{R}^{3})} \\ \leq& \| \Pi \| _{L^{(r+2)/2}}\| u \|^{(r-2)/2}_{L^{ (r+2) }(\mathbb{R}^{3})} \|   \nabla(|u|^{r/2})\| _{L^2(\mathbb{R}^{3})}.
\ea\ee
It follows from the pressure equation and  the Calder\'on-Zygmund theorem  that
\be\ba
\| \Pi \| _{L^{(r+2)/2}(\mathbb{R}^{3})}\leq C\| u \|^{2} _{L^{(r+2) }(\mathbb{R}^{3})}.
\ea\ee
Inserting this into \eqref{u3.11}, we conclude by the Cauchy-Schwarz inequality that
\be\ba\label{eq:u4.11}
 \B|\int_{\mathbb{R}^3}|\Pi|\,|u|^{(r-2)/2}|\nabla(|u|^{r/2})|d x  \B|
  \leq&  C\| u \|^{ r+2 }_{L^{ (r+2) }(\mathbb{R}^{3})} +\eta\|   \nabla(|u|^{r/2})\|^{2} _{L^2(\mathbb{R}^{3})}.
\ea\ee
We deduce from the interpolation inequality that
\begin{equation}\label{eq:u4.12}\ba
\norm{u}_{L^{r+2}(\mathbb{R}^{3})}
\le& C
\norm{u}_{L^{q}(\mathbb{R}^{3})}^{\,\frac{2q(r-1)}{(3r-q)(r+2)}}
 \norm{u}_{L^{3r}(\mathbb{R}^{3})}^{
 \frac{3r(r+2-q)}{(3r-q)(r+2)}}\\
 \le& C
\norm{u}_{L^{q}(\mathbb{R}^{3})}^{\,\frac{2q(r-1)}{(3r-q)(r+2)}}
\left(\norm{\nabla|u|^{\f{r}{2}}}_{L^{2}(\mathbb{R}^{3})} \right)^{
 \frac{6(r+2-q)}{(3r-q)(r+2)}},
\ea\end{equation}
where we required
\be\label{v14.5}
\frac{2q(r-1)}{(3r-q)(r+2)}\leq1.
\ee
Inserting \eqref{eq:u4.12} into \eqref{eq:u4.11}, we derive from the Young inequality that
\be\ba\label{u4.14}
 \B|\int_{\mathbb{R}^{3}}|\Pi|\,|u|^{(r-2)/2}|\nabla(|u|^{r/2})|d x  \B|
  \leq&  C\norm{u}_{L^{q}(\mathbb{R}^{3})}^{\,\frac{2q(r-1)}{(3r-q) }}
 \|\nabla|u|^{\f{r}{2}}\|_{L^{2}(\mathbb{R}^{3})} ^{
 \frac{6(r+2-q)}{(3r-q) }}+\eta\|   \nabla(|u|^{r/2})\|^{2} _{L^{2}(\mathbb{R}^{3})}\\ \leq&  C\norm{u}_{L^{q}(\mathbb{R}^{3})}^{\,\frac{2q(r-1)}{(2q-6) }}
+2\eta \|\nabla|u|^{\f{r}{2}}\|_{L^{2}(\mathbb{R}^{3})} ^{2}.
\ea\ee
Substituting \eqref{u4.14} into \eqref{u4.8} and choosing $\eta$ sufficiently small, we infer that
\be\label{u3.15}
\f{d}{dt}\int_{\mathbb{R}^{3}}|u|^{r}dx
+r\int_{\mathbb{R}^{3}}|\nabla u|^{2} |u|^{r-2} dx+ \f{4(r-2)}{2r}\int_{\mathbb{R}^{3}}|\nabla |u|^{\f{r}{2}}|^{2}dx
\leq C\norm{u}_{L^{q}(\mathbb{R}^{3})}^{\,\frac{2q(r-1)}{(2q-6) }}.
\ee
We can apply the Gronwall inequality to finish the proof if \eqref{v14.5} is confirmed. To this end, we choose $p=\frac{2q(r-1)}{(2q-6) }$, which leads to
\be\label{v14.7}
r=1+p(1-\f3q).
\ee
Combining \eqref{v14.5} and \eqref{v14.7}, we arrive at
$$
(p-q)(1-\f3q)\geq0.
$$
As a result, it is required $p\geq q$. In addition, we deduce from $r>2$ that
\be
\f{2}{p}+\f3q<1.
\ee
The case $\eqref{the1.1equ:r}_{1}$ is finished.
We turn our attentions to the case $p<q$. On account of the interpolation inequality, we notice that
\begin{equation}\label{eq:Lrinterpolation1}
\norm{u}_{L^{r+2}(\mathbb{R}^{3})}
\le C
\norm{u}_{L^{q}(\mathbb{R}^{3})}^{\,\frac{2q }{( q-r)(r+2)}}
 \norm{u}_{L^{ r}(\mathbb{R}^{3})}^{
 \frac{ r(q-r-2)}{( q-r)(r+2)}},
\end{equation}
where we need
\be\label{u4.9}
q>r+2.
\ee
Plugging \eqref{eq:Lrinterpolation1} into \eqref{eq:u4.11}, we remark that
\be\ba
 \B|\int_{\mathbb{R}^{3}}|\Pi|\,|u|^{(r-2)/2}|\nabla(|u|^{r/2})|d x  \B|
  \leq&  C\| u \|^{ r+2 }_{L^{ (r+2) }(\mathbb{R}^{3})} +\eta\|   \nabla(|u|^{r/2})\|^{2} _{L^2(\mathbb{R}^{3})}  \\ \leq&  C
\norm{u}_{L^{q}(\mathbb{R}^{3})}^{\,\frac{2q }{ q-r  }}
 \norm{u}_{L^{ r}(\mathbb{R}^{3})}^{
 \frac{ r(q-r-2)}{( q-r) }}
+2\eta \|\nabla|u|^{\f{r}{2}}\|_{L^2(\mathbb{R}^{3})} ^{2}.
\ea\ee
The remainder of the argument is analogous to \eqref{u3.15} and the rest proof is to ensure \eqref{u4.9}. Indeed,
we take $$p=\frac{2q }{ q-r  },$$
which means
\be\label{u4.11}
r=q(1-\f2p).\ee
It follows from
\eqref{u4.9} and \eqref{u4.11} that $q>p.$
We derive from $r>2$ that
\be
\f2p+\f2q<1.
\ee

\noindent(2) \underline{$H^s$ estimation.}\\
In view of the standard energy estimate, the integration by parts and the incompressible condition, we have
\be\label{3.1}
\f12\f{d}{dt}\|\Lambda^{s}u\|^2_{L^{2}(\mathbb{R}^{3})}+\|\Lambda^{s+1}u\|^2_{L^{2}(\mathbb{R}^{3})}= \langle\Lambda^{s}(u_{j} u_{i}) ,\Lambda^{s+1}u_{i}\rangle.
\ee
It follows from the H\"older inequality that
\be\label{3.2}|\langle\Lambda^{s}(u_{j} u_{i}) ,\Lambda^{s+1}u_{i}\rangle|\leq \|\Lambda^{s}(u_{j} u_{i})\|_{L^{2}(\mathbb{R}^{3})}\|\Lambda^{s+1}u\|_{L^{2}(\mathbb{R}^{3})}.
\ee
We deduce \wred{from} the product estimates for the fractional Laplacian \eqref{KPI}  and the Sobolev embedding that
\be\label{3.3}\|\Lambda^{s}(u_{j} u_{i})\|_{L^{2}(\mathbb{R}^{3})}\leq C\|\Lambda^{s}u\|_{L^{\f{2q}{q-2}}(\mathbb{R}^{3})}
\|u\|_{L^{q}(\mathbb{R}^{3})}.\ee
The fractional Gagliardo-Nirenberg inequality guarantees that
\be
\|\Lambda^{s}u\|_{L^{\f{2q}{q-2}}(\mathbb{R}^{3})}\leq C\|u\|^{\f{2(q-3)}{2qs+6-q}}_{L^{q}(\mathbb{R}^{3})}
\|\Lambda^{s+1}u\|_{L^{2}(\mathbb{R}^{3})}^{\f{2qs+12-3q}{2qs+6-q}},
\ee
where we require
\be\label{u4.2}
\f{s}{s+1}\leq\f{2qs+12-3q}{2qs+6-q}.
\ee
As a consequence,  we obtain
$$\|\Lambda^{s}(u_{j} u_{i})\|_{L^{2}(\mathbb{R}^{3})}\leq C\|u\|^{\f{2(q-3)}{2qs+6-q}+1}_{L^{q}(\mathbb{R}^{3})}
\|\Lambda^{s+1}u\|_{L^{2}(\mathbb{R}^{3})}
^{\f{2qs+12-3q}{2qs+6-q}}.$$
In view of the Young inequality, we find
$$\ba
|\langle\Lambda^{s}(u_{j} u_{i}) ,\Lambda^{s+1}u_{i}\rangle|\leq& C\|u\|^{\f{2(q-3)}{2qs+6-q}+1}_{L^{q}(\mathbb{R}^{3})}
\|\Lambda^{s+1}u\|_{L^{2}(\mathbb{R}^{3})}
^{\f{2qs+12-3q}{2qs+6-q}+1}\\
\leq& C\|u\|^{\f{2qs+q}{ q-3} }_{L^{q}(\mathbb{R}^{3})}+\f18\|\Lambda^{s+1}
u\|_{L^{2}(\mathbb{R}^{3})}^{2}.
\ea$$
Putting the above estimates together, we arrive at
$$
\f12\f{d}{dt}\|\Lambda^{s}u\|^2_{L^{2}(\mathbb{R}^{3})}
+\|\Lambda^{s+1}u\|^2_{L^{2}(\mathbb{R}^{3})}
\leq  C\|u\|^{\f{2qs+q}{ q-3} }_{L^{q}(\mathbb{R}^{3})}.
$$
To proceeding further,
we set $$p=\f{2qs+q}{ q-3},$$
which implies that
$$s=\f12\B[p(1-\f3q)-1\B].$$
Plugging this into \eqref{u4.2}, we get
$$3(3-q)(q-p)\geq0.$$
We derive from $r>2$ that
$$
\f1p+\f3q<1.
$$
The case $\eqref{the1.1equ:r}_{1}$ is proved. We turn our attention to $\eqref{the1.1equ:r}_{2}$.
By virtue of the interpolation inequality, we infer that
\be
\|\Lambda^{s}u\|_{L^{\f{2q}{q-2}}(\mathbb{R}^{3})}\leq \|\Lambda^{s}u\|^{\theta}_{L^{2}(\mathbb{R}^{3})}
\|\Lambda^{s}u\|^{1-\theta}_{L^{x}(\mathbb{R}^{3})},
\ee
where $x$ is determined later.\\
In the light of the fractional Gagliardo-Nirenberg inequality, we see that
\be
\|\Lambda^{s}u\|_{L^{x}(\mathbb{R}^{3})}
\leq  C\|u\|^{\theta_{1}}_{L^{q}(\mathbb{R}^{3})}
\|\Lambda^{s+1}u\|_{L^{2}(\mathbb{R}^{3})}^{1-\theta_{1}}.
\ee
According to the  fractional Gagliardo-Nirenberg inequality, we choose the max of $\theta_{1}=\f{1}{s+1}$ to make full use of $u\in L(0,T;L^{q}(\mathbb{R}^{3}))$. Hence, we choose $x=\f{2qs+2q}{2+sq} $
to get
$$\ba
\|\Lambda^{s}u\|_{L^{\f{2q}{q-2}}(\mathbb{R}^{3})}\leq C \|\Lambda^{s}u\|^{\f{q-2s-4}{q-2}}_{L^{2}(\mathbb{R}^{3})}
\|\Lambda^{s}u\|^{^{\f{2+2s}{q-2}}}_{L^{\f{2qs+2q}{2+sq}}(\mathbb{R}^{3})},
\\
\|\Lambda^{s}u\|_{L^{\f{2qs+2q}{2+sq}}(\mathbb{R}^{3})}
\leq  C\|u\|^{\f{1}{s+1}}_{L^{q}(\mathbb{R}^{3})}
\|\Lambda^{s+1}u\|_{L^{2}(\mathbb{R}^{3})}^{\f{s}{s+1}},
\ea$$
which turns out that
\be\ba\label{3.8}
\|\Lambda^{s}u\|_{L^{\f{2q}{q-2}}(\mathbb{R}^{3})}\leq C \|\Lambda^{s}u\|^{\f{q-2s-4}{q-2}}_{L^{2}(\mathbb{R}^{3})}
\|u\|^{\f{2}{ q-2}}_{L^{q}(\mathbb{R}^{3})}
\|\Lambda^{s+1}u\|_{L^{2}(\mathbb{R}^{3})}^{\f{2s}{q-2}}.\ea\ee
Inserting \eqref{3.8} into \eqref{3.3}, we discover that
$$\|\Lambda^{s}(u_{j} u_{i})\|_{L^{2}(\mathbb{R}^{3})}\leq C \|\Lambda^{s}u\|^{\f{q-2s-4}{q-2}}_{L^{2}(\mathbb{R}^{3})}
\|u\|^{1+\f{2}{ q-2}}_{L^{q}(\mathbb{R}^{3})}
\|\Lambda^{s+1}u\|_{L^{2}(\mathbb{R}^{3})}^{\f{2s}{q-2}}.$$
Combining the latter inequality, \eqref{3.1} and \eqref{3.2}, we know that
$$\ba
\f12\f{d}{dt}\|\Lambda^{s}u\|^2_{L^{2}(\mathbb{R}^{3})}
+\|\Lambda^{s+1}u\|^2_{L^{2}(\mathbb{R}^{3})}
\leq& C \|\Lambda^{s}u\|^{\f{q-2s-4}{q-2}}_{L^{2}(\mathbb{R}^{3})}
\|u\|^{1+\f{2}{ q-2}}_{L^{q}(\mathbb{R}^{3})}
\|\Lambda^{s+1}u\|_{L^{2}(\mathbb{R}^{3})}^{\f{2s}{q-2}+1}\\
\leq& C \|u\|^{\f{2q }{q-2s-2}}_{L^{q}(\mathbb{R}^{3})}\|\Lambda^{s}u\|^{ \f{2(q-2s-4)}{q-2s-2}}_{L^{2}(\mathbb{R}^{3})}
+\|\Lambda^{s+1}u\|_{L^{2}(\mathbb{R}^{3})}^{2},
\ea$$
where the Young inequality was used.\\
To proceed further, we write
$$
p=\f{2q }{q-2s-2},$$
which means
$$s=\f12\B[q\B(1-\f2p\B)-2\B]. $$
In the above deduction, we required
$0<\f{q-2s-4}{q-2}<1$ and  $q-2s-4=2(\f{q}{p}-1)>0$, which implies that ${q}>{p}$. In addition, we derive from $s>0$ that
$$\f1p+\f1q<\f12.$$
The proof of Theorem \ref{the1.0} is completed.
\end{proof}
\subsection{The supercritical regularity of the gradient of the velocity}

\begin{proof}[Proof of Theorem \ref{the2.0}]
 \underline{$H^s$ estimation.}\\
The incompressible condition allow us to get
\be\label{43.1}
\langle u\cdot\nabla\wred{\Lambda^{s}u}, \Lambda^{s}u \rangle=0.\ee
Multiplying the Navier-Stokes equations with $\Lambda^{2s}u$, using the divergence free condition and \eqref{3.1}, we know that
$$
\f12\f{d}{dt}\|\Lambda^{s}u\|^2_{L^{2}(\mathbb{R}^{3})}+\|\Lambda^{s+1}u\|^2_{L^{2}(\mathbb{R}^{3})}=-\langle\Lambda^{s}(u\cdot\nabla u)-u\cdot\nabla(\Lambda^{s}u),\Lambda^{s}u\rangle.
$$
The H\"older inequality guarantees that
$$ |\langle\Lambda^{s}(u\cdot\nabla u)-u\cdot\nabla(\Lambda^{s}u),\Lambda^{s}u\rangle|
\leq\|\Lambda^{s}(u\cdot\nabla u)-u\cdot\nabla(\Lambda^{s}u)\|_{L^{\f{2q}{q+1}}(\mathbb{R}^{3})}\|\Lambda^{s}u\|_{L^{\f{2q}{q-1}}(\mathbb{R}^{3})}.$$
By means of  the Leibniz rule for
fractional derivatives  \eqref{KPC}, we infer that
$$
\|\Lambda^{s}(u\cdot\nabla u)-u\cdot\nabla(\Lambda^{s}u)\|_{L^{2}(\mathbb{R}^{3})}\leq C
\|\nabla u\|_{L^{q}(\mathbb{R}^{3})}\|\Lambda^{s} u\|_{L^{\f{2q}{q-1}}(\mathbb{R}^{3})},{p>2}.
$$
Consequently, we arrive at
\be\label{5.2}
\f12\f{d}{dt}\|\Lambda^{s}u\|^2_{L^{2}(\mathbb{R}^{3})}+\|\Lambda^{s+1}u\|^2_{L^{2}(\mathbb{R}^{3})}\leq C
\|\nabla u\|_{L^{q}(\mathbb{R}^{3})} \|\Lambda^{s}u\|_{ L^{\f{2q}{q-1}}(\mathbb{R}^{3})}^{2}.
\ee
We conclude by the fractional   Gagliardo-Nirenberg inequality   and   the Sobolev inequality that,
\be\label{u5.3}
 \|\Lambda^{s}u\|_{ L^{\f{2q}{q-1}}(\mathbb{R}^{3})}\leq C
 \|\nabla u\|_{L^{q}(\mathbb{R}^{3})}^{\f{3}{5q-6-2qs}} \|\Lambda^{s}u\|_{ L^{2}(\mathbb{R}^{3})}^{\f{5q-9-2qs}{5q-6-2qs}},
\ee
where
\be\label{uhscase2}
0\leq\f{3}{5q-6-2qs}<1.
\ee
Inserting \eqref{u5.3} into \eqref{5.2}, we obtain
\be\label{u3.2}
 \f{d}{dt}\|\Lambda^{s}u\|^2_{L^{2}(\mathbb{R}^{3})}+\|\Lambda^{s+1}u\|^2_{L^{2}(\mathbb{R}^{3})}\leq C \|\nabla u\|_{L^{q}(\mathbb{R}^{3})}^{1+\f{3}{5q-6-2qs}} \|\Lambda^{s}u\|_{ L^{2}(\mathbb{R}^{3})}^{\f{2(5q-9-2qs)}{5q-6-2qs}}.
\ee
Before going further, we write
$$p=1+\f{3}{5q-6-2qs},$$
which yields that
$$s=\f{5}{2}-\f{3p}{q(p-1)}.
$$
We derive from $s>2$ that
$$
\f1p+\f{6}{5q}<1.
$$
In addition, in view of
\eqref{uhscase2}, we know that
$$\f{3}{5q-6-2qs }=\f{6}{p-1}-3=\f{9-3p}{p-1}\geq0,$$
which yields that $p\leq3.$\\
It is a position to apply the Gronwall inequality to \eqref{u3.2} to deduce the desailed estimate.
The case is completed.

For the case  $p<3,$  by means of Sobolev embedding, we find
$$\|\Lambda^{s}u\|_{ L^{\f{3q}{qs-q+3}}(\mathbb{R}^{3})}\leq C
\|\nabla u\|_{L^{q}(\mathbb{R}^{3})}.
$$
We deduce the fractional   Gagliardo-Nirenberg inequality     and the Sobolev inequality that
\be\ba\label{u5.6}
 \|\Lambda^{s}u\|_{ L^{\f{2q}{q-1}}(\mathbb{R}^{3})}\leq& C
\|\Lambda^{s}u\|_{ L^{\f{3q}{qs-q+3}}(\mathbb{R}^{3})}^{\f{3-2q}{3q -6-2sq} } \|\Lambda^{s+1}u\|_{ L^{2}(\mathbb{R}^{3})}^{\f{5q-9-2sq}{3q -6-2sq} }\\ \leq& C
\|\nabla u\|_{ L^{q}(\mathbb{R}^{3})}^{\f{3-2q}{3q -6-2sq} } \|\Lambda^{s+1}u\|_{ L^{2}(\mathbb{R}^{3})}^{\f{5q-9-2sq}{3q -6-2sq} },
\ea\ee
where it is required that
\be\label{u5.7}
0<\f{3-2q}{3q -6-2sq}<1.
\ee
Inserting \eqref{u5.6} into \eqref{5.2}, we know that
\be\label{u4.8}\ba
 \f{d}{dt}\|\Lambda^{s}u\|^2_{L^{2}(\mathbb{R}^{3})}+\|\Lambda^{s+1}u\|^2_{L^{2}(\mathbb{R}^{3})}
\leq& C\|\nabla u\|_{ L^{q}(\mathbb{R}^{3})}^{1+\f{2(3-2q)}{3q -6-2sq} } \|\Lambda^{s+1}u\|_{ L^{2}(\mathbb{R}^{3})}^{\f{2(5q-9-2sq)}{3q -6-2sq} }\\
\leq &C\|\nabla u\|_{ L^{q}(\mathbb{R}^{3})}^{  \f{q+2sq}{2q-3}} +\|\Lambda^{s+1}u\|_{ L^{2}(\mathbb{R}^{3})}^{2 }.
\ea\ee
To apply the Gronwall inequality to the latter inequality, we will prove \eqref{u5.7}.
We set
 $$p=\f{q+2sq}{2q-3},$$ to get
 \be\label{u5.8}
 s=p-\f{3p+q}{2q}.
 \ee
Combining \eqref{u5.8} and \eqref{u5.7}, we get $p>3.$

 \underline{$L^r$ estimation.}\\

Integration by parts, we infer from the H\"older inequality that
\be
\ba\label{ubefore-young-B}
 \B|r\int_{\mathbb{R}^{3}}\nabla\Pi \cdot u|u|^{r-2} dx\B  |\leq C\|\nabla u\|_{L^q(\mathbb{R}^{3})}\|\Pi\|_{L^{q_{1}}(\mathbb{R}^{3})}\||u|^{r-2}\|_{L^{q_{2}}(\mathbb{R}^{3})},
 \ea\ee
 where
 $$\f1q +\f1q_{1}+\f1q_{2}=1.$$
We deduce form the pressure equation and the Calder\'on-Zygmund theory that
 \be\label{u5.11}\|\Pi\|_{L^{q_{1}}(\mathbb{R}^{3})}\leq C\|u\|^{2}_{L^{2q_{1}}(\mathbb{R}^{3})}
 \ee
To proceed further, we set $(r-2)q_{2}=2q_{1}$ to get $q_{1}=\f{qr}{2(q-1)}$. Hence,  we conclude by \eqref{u5.11} that
 \be
\ba\label{u5.12}
 \B|r\int\nabla\Pi \cdot u|u|^{r-2} dx\B  |\leq C\|\nabla u\|_{L^q(\mathbb{R}^{3})} \| u \|^{r}_{L^{\f{qr}{ q-1 }}(\mathbb{R}^{3})}
 \ea\ee
Plugging \eqref{u5.12} into
\eqref{u4.8}, we see that
 \be\ba\label{u5.13}
&\f{d}{dt}\int_{\mathbb{R}^{3}}|u|^{r}dx
+r\int_{\mathbb{R}^{3}}|\nabla u|^{2} |u|^{r-2} dx+ \f{4(r-2)}{r}\int_{\mathbb{R}^{3}}|\nabla |u|^{\f{r}{2}}|^{2} dx
\\\leq &C\|\nabla u\|_{L^q(\mathbb{R}^{3})} \| u \|^{r}_{L^{\f{qr}{ q-1 }}(\mathbb{R}^{3})}
\ea\ee
Invoking the Gagliardo-Nirenberg inequality, we discover that
 \be\ba\label{u5.14}
 \| u \| _{L^{\f{qr}{ q-1 }}}\leq \| u \| _{L^{r}(\mathbb{R}^{3})} ^{\f{rq-3r+3q-3}{rq-3r+3q}}\| \nabla u \|^{ \f{ 3}{rq-3r+3q}}_{L^{r}(\mathbb{R}^{3})},
 \ea\ee
 where
\be\label{tiduc}
0\leq\f{ 3}{rq-3r+3q}\leq1.
\ee
With the help of \eqref{u5.14}, we reformulate  \eqref{u5.13} as
  \be\ba\label{u5.16}
&\f{d}{dt}\int_{\mathbb{R}^{3}}|u|^{r}dx
+r\int_{\mathbb{R}^{3}}|\nabla u|^{2} |u|^{r-2} dx+ \f{4(r-2)}{2r}\int_{\mathbb{R}^{3}}|\nabla |u|^{\f{r}{2}}|^{2} dx
\\\leq &C\|\nabla u\|_{L^q(\mathbb{R}^{3})}^{1+\f{ 3r}{rq-3r+3q}} \| u \| ^{ \f{r(rq-3r+3q-3)}{rq-3r+3q}}_{L^{\f{qr}{ q-1 }}(\mathbb{R}^{3})}.
\ea\ee
Before we employ the Gronwall inequality to the latter inequality, we need to  verify \eqref{tiduc}.
 Hence, we  $p=1+\f{ 3r}{rq-3r+3q}$, which helps us to get
$$ r=\f{3q(p-1)}{3p-q(p-1)}. $$
 Based on this, we derive from  \eqref{tiduc}
 that
$$
 2q\geq3p-pq.
$$
In addition, we deduce from  $r>2$ that
 $$\f1p+\f{6}{5q}<1.$$
 With this in hand, we complete the proof by the Gronwall inequality.
 This case is completed.

It remains to consider the case $2q<3p-pq$.
 The interpolation inequality and Sobolev inequality allow us to obtain
 \be\ba\label{tidu5.17}
 \| u \| _{L^{\f{qr}{ q-1 }}(\mathbb{R}^{3})}\leq& \| u \| _{L^{\f{3q}{3-q}}(\mathbb{R}^{3})} ^{ \f{2q-3}{3r-rq-q}}\|   u \|^{ \f{3r-rq-3q+3}{3r-rq-q}}_{L^{3 r}(\mathbb{R}^{3})}\\
 \leq& C\| \nabla u \| _{L^{q}(\mathbb{R}^{3})} ^{ \f{2q-3}{3r-rq-q}}\|   \nabla|u|^{\f{r}{2}} \|^{ \f{2(3r-rq-3q+3)}{r(3r-rq-q)}}_{L^{2}(\mathbb{R}^{3})},
 \ea\ee
 where we have used \eqref{lpbcy} and
 \be\label{tidu4.18}
0\leq\f{2q-3}{3r-rq-q}\leq1.
 \ee
 Inserting \eqref{tidu5.17} into \eqref{u4.8}, we end up with
  \be\ba\label{tidu5.19}
&\f{d}{dt}\int_{\mathbb{R}^{3}}|u|^{r}dx
+r\int_{\mathbb{R}^{3}}|\nabla u|^{2} |u|^{r-2} dx+ \f{4(r-2)}{2r}\int_{\mathbb{R}^{3}}|\nabla |u|^{\f{r}{2}}|^{2} dx
\\\leq &C\|\nabla u\|_{L^q(\mathbb{R}^{3})}^{1+\f{r(2q-3)}{3r-rq-q}} \|   \nabla|u|^{\f{r}{2}} \|_{L^2(\mathbb{R}^{3})} ^{ \f{2(3r-rq-3q+3)}{ (3r-rq-q)}}
\\\leq &C\|\nabla u\|_{L^q(\mathbb{R}^{3})}^{ \f{qr-q}{2q-3  }} +\eta\|   \nabla|u|^{\f{r}{2}} \|_{L^2(\mathbb{R}^{3})}^{2}.
\ea\ee
We set $p=\f{qr-q}{2q-3  }$ to obtain
\be
r=2p-\f{3p}{q}+1
\ee
Combining this and \eqref{tidu5.19}, we arrive at
$$
(2q-3)(3p-pq-2q)\geq0.
$$
Hence, we require  $2q\leq 3p-pq$. Finally, we deduce from $r>2$ that
$\f1p+\f3q<2.$
The proof of this theorem is completed.

\end{proof}

\section{Integrability   of solutions to the Navier-Stokes equations}\label{sec4}
\subsection{The supercritical regularity of the  pressure}
\begin{proof}[Proof of Theorem \ref{the3.0}]
With the help of integration by parts, we notice that
$$\B|r\int_{\mathbb{R}^{3}}\nabla\Pi \cdot u|u|^{r-2} dx\B  |=\B|\int|\Pi|\,|u|^{(r-2)/2}|\nabla(|u|^{r/2})|d x  \B|.$$
Hence, taking advantage of the H\"older inequality, we have
 \be\ba\label{6.1}
 \B|r\int_{\mathbb{R}^{3}}\nabla\Pi \cdot u|u|^{r-2} dx\B  |
\leq&C\| \Pi \| _{L^q(\mathbb{R}^{3})}\||u|^{(r-2)/2}\|_{L^{\f{2q}{q-2}}(\mathbb{R}^{3})} \|   \nabla(|u|^{r/2})\| _{L^2(\mathbb{R}^{3})} \\ \leq&C\| \Pi \| _{L^q(\mathbb{R}^{3})}\| u \|^{(r-2)/2}_{L^{\f{ q(r-2)}{q-2}}(\mathbb{R}^{3})} \|   \nabla(|u|^{r/2})\| _{L^2(\mathbb{R}^{3})}
\ea\ee
where we require $r>2$.\\
Thanks to the interpolation inequality, we obtain
  \be\ba\label{6.2}
 \| u \| _{L^{\f{ q(r-2)}{q-2}}(\mathbb{R}^{3})}\leq  \| u \|^{\f{rq-3r+q}{q(r-2)}} _{L^{r}(\mathbb{R}^{3})} \| u \| _{L^{3r}(\mathbb{R}^{3})}^{\f{ 3r-3q}{q(r-2)}} \leq  \| u \|^{\f{rq-3r+q}{q(r-2)}} _{L^{r}(\mathbb{R}^{3})}  \|\nabla(|u|^{r/2}) \|_{L^{2}(\mathbb{R}^{3})}^{\f{ 2(3r-3q)}{r q(r-2)}},
 \ea\ee
 where we used
 $r>q$ and $r>2$ and
 \be\label{pc03.5}
 rq-3r+q\geq0.
 \ee
In view of \eqref{6.2}, we rewrite \eqref{6.1} as
 \be\ba\label{6.4}
 \B|\int_{\mathbb{R}^{3}}|\Pi|\,|u|^{(r-2)/2}|\nabla(|u|^{r/2})|d x  \B|\leq&\| \Pi \| _{L^q(\mathbb{R}^{3})} \| u \|^{\f{rq-3r+q}{2q }} _{L^{r}(\mathbb{R}^{3})}  \|\nabla(|u|^{r/2}) \|_{L^{2}(\mathbb{R}^{3})}^{1+\f{  (3r-3q)}{r q }} \\
 \leq&C\| \Pi \| _{L^q(\mathbb{R}^{3})} ^{\f{2rq}{rq-3r+3q}}\| u \|^{\f{r(rq-3r+q)}{rq-3r+3q }} _{L^{r}(\mathbb{R}^{3})} + \eta\|\nabla(|u|^{r/2}) \|_{L^{2}(\mathbb{R}^{3})}^{2},
 \ea\ee
where the Young inequality was used.\\
A combination of \eqref{u4.8} and \eqref{6.4}, we infer that
\be\ba\label{6.5}
& \f{d}{dt}\int_{\mathbb{R}^{3}}|u|^{r}dx
+r\int_{\mathbb{R}^{3}}|\nabla u|^{2} |u|^{r-2} dx+ \f{4(r-2)}{2r}\int_{\mathbb{R}^{3}}|\nabla |u|^{\f{r}{2}}|^{2} dx\\
\leq & C\| \Pi \| _{L^q(\mathbb{R}^{3})} ^{\f{2rq}{rq-3r+3q}}\| u \|^{\f{r(rq-3r+q)}{rq-3r+3q }} _{L^{r}(\mathbb{R}^{3})}.\ea\ee
 To proceed further, we write
 $p=\f{2rq}{rq-3r+3q}$ to get
  $$\ba
 r=\f{3pq}{3p+2q-pq}.
 \ea
 $$
This together with
 \eqref{pc03.5} implies that
 $$\ba
 q\geq3p/(p+1).
 \ea
 $$
 According to $r>2$, we get
 $$
 \f2p+\f3q<\f52.$$
 Thanks to $r>q$, we know that $p>2$.
 It follows from $  q\geq\frac{3p}{p+1}$ and $p>2$ that $$
 \f1p+\f3q<2.
 $$
It is a position to apply the Gronwall inequality to \eqref{6.5} to complete the proof.

 This case is completed.

Next, we focus on the case $q\geq3p/(p+1)$. By means of the H\"older inequality, we know that
 \be\ba\label{6.7}
&\B|\int_{\mathbb{R}^{3}}|\Pi|\,|u|^{(r-2)/2}|\nabla(|u|^{r/2})|d x\B|\\
\leq&\||\Pi|^{\theta}\|_{L^{\f{q}{\theta}}(\mathbb{R}^{3})} \||\Pi|^{1-\theta}\|_{L^{\f{3r}{2(1-\theta) }}(\mathbb{R}^{3})} \||u|^{\f{r-2}{2}}\|_{L^{\f{6r}{r-2}}(\mathbb{R}^{3})} \|\nabla(|u|^{r/2}) \|_{L^{2}(\mathbb{R}^{3})},
\ea\ee
 where
 \begin{equation}\label{5.7eq:holder-exponents}
\frac\theta q+\frac12+\frac{2(1-\theta)}{3r}+\frac{r-2}{6r}=1.
\end{equation}
As a consequent, we have
\be\label{pcase1cita}
\theta=\f{q(r-1)}{3r-2q}<1.\ee
In the light of the Calder\'on-Zygmund theorem and \eqref{lpbcy}, we infer that
\be\| \Pi \| _{\f{3r}{2  }(\mathbb{R}^{3})}\leq C
\| u \|^{2}_{ L^{3r}(\mathbb{R}^{3}) }\leq C
\|\nabla(|u|^{r/2}) \|_{L^{2}(\mathbb{R}^{3})}^{\f{2}{r }}.
\ee
Consequently, inequality \eqref{6.7} casts to
 \begin{align}\label{6.9}
&\B|\int_{\mathbb{R}^{3}}|\Pi|\,|u|^{(r-2)/2}|\nabla(|u|^{r/2})|d x\B|\\
\leq&\| \Pi \|^{\f{q(r-1)}{3r-2q}}_{L^q(\mathbb{R}^{3})} \| \Pi \|^{\f{3r-qr-q}{3r-2q}}_{L^{\f{3r}{2  }}(\mathbb{R}^{3})} \| u \|^{\f{r-2}{2}}_{L^{3r}(\mathbb{R}^{3})} \|\nabla(|u|^{r/2}) \|_{L^{2}(\mathbb{R}^{3})}\\
\leq&\| \Pi \|^{\f{q(r-1)}{3r-2q}}_{L^q(\mathbb{R}^{3})} \|\nabla(|u|^{r/2}) \|^{\f{2(3-4q+3r)}{3r-2q}}_{L^{2}(\mathbb{R}^{3})}\\
\leq&C\| \Pi \|^{\f{q(r-1)}{ 2q-3}}_{L^q(\mathbb{R}^{3})} +\|\nabla(|u|^{r/2}) \|^{2}_{L^{2}(\mathbb{R}^{3})},
\end{align}
Substituting \eqref{6.9} into
 \eqref{u4.8}, we arrive at
\be\ba\label{6.13}
  \f{d}{dt}\int_{\mathbb{R}^{3}}|u|^{r}dx
+r\int_{\mathbb{R}^{3}}|\nabla u|^{2} |u|^{r-2} dx+ \f{4(r-2)}{2r}\int_{\mathbb{R}^{3}}|\nabla |u| |^{2} |u|^{r-2} dx\leq
C\| \Pi \|^{\f{q(r-1)}{ 2q-3}}_{L^q(\mathbb{R}^{3})}.
\ea\ee
To apply the Gronwalll inequality to the latter inequality, we need to show \eqref{pcase1cita}. To this end, we choose $p=\f{q(r-1)}{ 2q-3}$. Hence, we find $ r=3-p\left(\frac2p+\frac3q-2\right)$
It follows from this and \eqref{pcase1cita} that
\be\label{pc13.10}
q<\frac{3p}{p+1}\ee
which turns out that $r<p$.
 In addition, we derive from $r>2$ that
 $$
 \f1p+\f3q<2.
 $$
 The Gronwall inequality and \eqref{6.13} allow us to finish the proof of this part.
 This case is completed.

 With the help of the H\"older inequality, we see that
  \be\ba\label{6.15}
&\B|\int_{\mathbb{R}^{3}}|\Pi|\,|u|^{(r-2)/2}|\nabla(|u|^{r/2})|d x\B| \\
\leq&\||\Pi|^{\theta}\|_{L^{\f{q}{\theta}}(\mathbb{R}^{3})} \||\Pi|^{1-\theta}\|_{L^{\f{ r}{2(1-\theta) }}(\mathbb{R}^{3})} \||u|^{\f{r-2}{2}}\|_{L^{\f{2r}{r-2}}(\mathbb{R}^{3})} \|\nabla(|u|^{r/2}) \|_{L^{2}(\mathbb{R}^{3})},
\ea\ee
 where
 \begin{equation}\label{5.17eq:holder-exponents}
\frac\theta q+\frac{2(1-\theta)}{ r}+\frac{r-2}{2r}+\frac12=1.
\end{equation}
 Consequently, we notice that
\be \label{prc3}\theta=\f{q}{2q-r}<1.\ee
We derive from the pressure equation and
 the Calder\'on-Zygmund theorem that
 $$ \| \Pi \|_{L^{\f{ r}{2 }}(\mathbb{R}^{3})} \leq C\| u \|^{2}_{L^r(\mathbb{R}^{3})}.
 $$
 As a result, we rewrite \eqref{6.15} as
$$\ba
 \B|\int_{\mathbb{R}^{3}}|\Pi|\,|u|^{(r-2)/2}|\nabla(|u|^{r/2})|d x\B|
\leq \||\Pi| \|^{\f{q}{2q-r}}_{ L^{q}(\mathbb{R}^{3}) }   \||u \|^{1+\f{r}2-\f{2q}{2q-r}}_{L^r(\mathbb{R}^{3})} \|\nabla(|u|^{r/2}) \|_{L^{2}(\mathbb{R}^{3})}\\
\leq C\|  \Pi  \|^{\f{2q}{2q-r}}_{ L^{q}(\mathbb{R}^{3}) }   \||u \|^{2+ r -\f{4q}{2q-r}}_{L^r(\mathbb{R}^{3})} +\eta\|\nabla(|u|^{r/2}) \|_{L^{2}(\mathbb{R}^{3})}.\ea$$
Inserting this into
\eqref{u4.8}, we end up with
\be\ba\label{6.19}
  &\f{d}{dt}\int_{\mathbb{R}^{3}}|u|^{r}dx
+r\int_{\mathbb{R}^{3}}|\nabla u|^{2} |u|^{r-2} dx+ \f{4(r-2)}{2r}\int_{\mathbb{R}^{3}}|\nabla |u| |^{2} |u|^{r-2} dx\\
\leq&
C\| \Pi  \|^{\f{2q}{2q-r}}_{ L^{q} (\mathbb{R}^{3})}   \||u \|^{2+ r -\f{4q}{2q-r}}_{L^r(\mathbb{R}^{3})} .
\ea\ee
We need to prove \eqref{prc3}. To do so, we take $p=\f{2q}{2q-r}$, which leads to $r=2q\left(1-\frac1p\right)$.
A combination this and  \eqref{prc3}, we get $p<2.$
 Moreover, we deduce from $r>2$ that $$\f1p+\f1q<1.$$
 It suffices to apply the Gronwall inequality to finish the proof.
 This completes the proof of this theorem.
 \end{proof}
 \subsection{The supercritical regularity of the gradient of the pressure}

\begin{proof}[Proof of Theorem \ref{the4.0}]

In the light of the H\"older inequality, we observe that
\be
\ba \label{tip5.39}
 \B|r\int_{\mathbb{R}^{3}}\nabla\Pi\cdot  u|u|^{r-2} dx\B  |
&\leq C\|\nabla\Pi\|_{L^q(\mathbb{R}^{3})}
\||u|^{r-1}\|_{L^{\f{q}{q-1}}(\mathbb{R}^{3})}\\
&\leq C\|\nabla\Pi\|_{L^q(\mathbb{R}^{3})}
\| u \|^{r-1}_{L^{\f{q(r-1)}{q-1}}(\mathbb{R}^{3})}.
\ea\ee
In view of the interpolation inequality and \eqref{lpbcy}, we discover that
\be\label{tip5.40}
\ba
\| u \|_{L^{\f{q(r-1)}{q-1}}(\mathbb{R}^{3})}
 \le&\norm{u}_{L^r(\mathbb{R}^{3})}^{ \frac{2rq-3r+q}{2q(r-1)}}
\norm{u}_{L^{3r}(\mathbb{R}^{3})}^{\frac{3(r-q)}{2q(r-1)}} \\
\le& C\norm{u}_{L^r(\mathbb{R}^{3})}^{ \frac{2rq-3r+q}{2q(r-1)}}
\norm{\nabla|u|^{\f{r}{2}}}_{L^{2}(\mathbb{R}^{3})}^{\frac{3(r-q)}{rq(r-1)}},
\ea\ee
where we need
\be\label{pti3.19}
0\leq\frac{3(r-q)}{2q(r-1)} \leq1.
\ee
Plugging \eqref{tip5.40} into \eqref{tip5.39}, we notice that
\be\label{6.22}\ba
 \B|r\int_{\mathbb{R}^{3}}\nabla\Pi\cdot\cdot u|u|^{r-2} dx  \B|
&\leq C\|\nabla\Pi\|_{L^q(\mathbb{R}^{3})}
\norm{u}_{L^r(\mathbb{R}^{3})}^{ \frac{2rq-3r+q}{2q }}
\norm{\nabla|u|^{\f{r}{2}}}_{L^{2}(\mathbb{R}^{3})}^{\frac{3(r-q)}{rq }}\\
&\leq C\|\nabla\Pi\|_{L^q(\mathbb{R}^{3})}^{\f{2qr}{2qr-3r+3q}}
\norm{u}_{L^r(\mathbb{R}^{3})}^{ \frac{r(2rq-3r+q)}{2qr-3r+3q }}
+\f18\norm{\nabla|u|^{\f{r}{2}}}_{L^{2}(\mathbb{R}^{3})}^{2}.
\ea\ee
Before going further, we set $\f{2qr}{2qr-3r+3q}=p$ to get $$r=\frac{3pq}{2q+3p-2pq}.$$
We deduce from this and
\eqref{pti3.19} that
$q\ge3p/ (2p+1)$. In addition, it follows from $r>2$ that $\frac{2} {p}+\frac{3}{q}<\f72.$
Plugging \eqref{6.22}     into \eqref{u4.8}, we have
$$\ba&\f{d}{dt}\int_{\mathbb{R}^{3}}|u|^{r}dx
+r\int_{\mathbb{R}^{3}}|\nabla u|^{2} |u|^{r-2} dx+ \f{4(r-2)}{2r}\int_{\mathbb{R}^{3}}|\nabla |u| |^{2} |u|^{r-2} dx\\\leq& C\|\nabla\Pi\|_{L^q(\mathbb{R}^{3})}^{\f{2qr}{2qr-3r+3q}}
\norm{u}_{L^r(\mathbb{R}^{3})}^{ \frac{r(2rq-3r+q)}{2qr-3r+3q }}.\ea$$
It is enough to apply the Gronwall inequality   to complete the proof of this part.
This case is completed.

It remains to show the case $q<3p/ (2p+1)$.
With the help of H\"older's inequality, we arrive at
\be
\ba\label{before-young-B5.43}
 \B|r\int_{\mathbb{R}^{3}}\nabla\Pi \cdot u|u|^{r-2} dx   \B|
&\leq C\|\nabla\Pi\|_{L^q(\mathbb{R}^{3})}^{\theta}
\|\nabla\Pi\|_{L^{3r/(r+2)}(\mathbb{R}^{3})}^{1-\theta}
\|u\|_{L^{3r}(\mathbb{R}^{3})}^{r-1},
\ea\ee
where
\[
\frac{r-1}{3r}+\frac\theta q+(1-\theta)\frac{r+2}{3r}=1.
\]
As a consequence, we find
\begin{equation}\label{theta-B}
\theta=\frac{q(r-1)}{3r -rq-2q}<1.
\end{equation}
 The pressure equations  and the Calder\'on-Zygmund theorem   allow us to get
\be \norm{\nabla\Pi}_{L^{3r/(r+2)}(\mathbb{R}^{3})}\leq  C \norm{|u|\,|\nabla u }_{L^{3r/(r+2)}(\mathbb{R}^{3})},\ee
 which together with the
  H\"older  inequality  and \eqref{lpbcy} implies
\be\ba \label{pressure-diss}
\norm{\nabla\Pi}_{L^{3r/(r+2)}(\mathbb{R}^{3})}
&\le C \||u|^{(r-2)/2}|\nabla u|\|_{L^2(\mathbb{R}^{3})}
\||u|^{(4-r)/2}\|_{L^{3r}(\mathbb{R}^{3})}\\&\le C_r\||u|^{(r-2)/2}|\nabla u|\|_{L^2(\mathbb{R}^{3})}
\| u \|^{(4-r)/2}_{L^{3r}(\mathbb{R}^{3})}\\
&\le C \||u|^{(r-2)/2}|\nabla u|\|_{L^2(\mathbb{R}^{3})}\|\nabla|u|^{\f{r}{2}}\|^{\f{4-r}{r}}_{L^2(\mathbb{R}^{3})}.
 \ea\ee
Substituting \eqref{pressure-diss} into \eqref{before-young-B5.43},
we conclude by  \eqref{lpbcy} that
\be
\ba\label{before-young-B}
 \B|r\int_{\mathbb{R}^{3}}\nabla\Pi\cdot  u|u|^{r-2} dx  \B|
&\leq C\|\nabla\Pi\|_{L^q(\mathbb{R}^{3})}^{\frac{q(r-1)}{3r -qr-2q}}
\|\nabla\Pi\|_{L^{3r/(r+2)}(\mathbb{R}^{3})}^{\frac{3r-2rq-q}{3r -qr-2q}}
\|\nabla|u|^{\f{r}{2}}\|_{L^2(\mathbb{R}^{3})}^{\f{2(r-1)}{r}}\\&\leq C\|\nabla\Pi\|_{L^q(\mathbb{R}^{3})}^{\frac{q(r-1)}{3r -qr-2q}}
( \||u|^{(r-2)/2}|\nabla u|\|_{L^2(\mathbb{R}^{3})}+\|\nabla|u|^{\f{r}{2}}\|_{L^2(\mathbb{R}^{3})})^{\frac{2(3r-rq+3-5q)}{3r -qr-2q}}\\&\leq C\|\nabla\Pi\|_{L^q}^{\frac{q(r-1)}{3 q-3}}
+\eta( \||u|^{(r-2)/2}|\nabla u|\|_{L^2(\mathbb{R}^{3})}+\|\nabla|u|^{\f{r}{2}}\|_{L^2(\mathbb{R}^{3})})^{2}.
\ea\ee
Combining this and  \eqref{u4.8}, we know that
$$\ba \f{d}{dt}\int_{\mathbb{R}^{3}}|u|^{r}dx
+r\int_{\mathbb{R}^{3}}|\nabla u|^{2} |u|^{r-2} dx+ \f{4(r-2)}{2r}\int_{\mathbb{R}^{3}}|\nabla |u| |^{2} |u|^{r-2} dx \leq C\|\nabla\Pi\|_{L^q(\mathbb{R}^{3})}^{\frac{q(r-1)}{3 q-3}}.
\ea$$
To apply Gronwall inequality, we will verify \eqref{theta-B}. To this end, we set $\frac{q(r-1)}{3 q-3}=p$, which means
$$ r=1+3p-\frac{3p}{q}.$$
It follows from this and
\eqref{theta-B} that
$q<3p/ (2p+1)$. We also deduce from $q<3p/ (2p+1)$ that $\frac\theta q<1$.
Moreover, we derive from $r>2$ that $\f{1}{3p}+\f1q<1.$
This proves this theorem.
 \end{proof}

		\section*{Acknowledgements}

The research of Wang was partially supported by the
National Natural Science Foundation of China under grant (No. 11971446 and No. 12071113), sponsored
by Natural Science Foundation of Henan (No. 232300421077) and by Fundamental Research Fund of
Zhengzhou University of Light Industry (No. 23XJCYJ078). The research of Wei was partially supported by the National Natural Science
Foundation of China under grant (No. 11601423 and No. 12271433). The research of Ye was partially sponsored by National Natural Science Foundation of China (No. 11701145) and Natural
Science Foundation of Henan (No. 232300420111).


\begin{thebibliography}{00}










\bibitem{[Barker]}
T. Barker.  Higher integrability and the number of singular points for the Navier–Stokes equations with a scale-invariant
bound. Proc. Amer. Math. Soc. Ser. B 11 (2024), 436--451.


\bibitem{[BW]} T. Barker and  W. Wang.
Estimates of the singular set for the Navier-Stokes equations with supercritical assumptions on the pressure. J.  Differential Equations.   365 (2023), 379--407.



\bibitem{[Beirao da Veiga]}
H. Beirao da Veiga. A new regularity class for the Navier-Stokes equations in $\mathbb{R}^{n}$.
Chinese Annals of Mathematics. Series B, 16 (1995), 407--412.

\bibitem{[BY]}H. Beirao da Veiga and J. Yang. On the Shinbrot's criteria for energy equality to Newtonian fluids: a simplified proof, and an extension of the range of application. Nonlinear Anal. 196 (2020), 111809, 4 pp.
\bibitem{[BY2]}
H. Beirao da Veiga and J.  Yang. On the energy equality for solutions to Newtonian and non-Newtonian fluids. Nonlinear Anal. 185 (2019), 388--402.     

\bibitem{[BY24]}
H. Beirao da Veiga and J.  Yang. The relations between H\"{o}lder continuity assumptions on the direction of vorticity and energy equality. J. Geom. Anal. 35 (2025), Paper No. 15, 14 pp.




\bibitem{[BG]}
 L. C. Berselli and  G. P. Galdi.  Regularity criteria involving the pressure for the weak solutions to the Navier-Stokes equations.
Proc. Am. Math. Soc. 130 (2002), 3585--3595.

\bibitem{[BC]}
L. C. Berselli and E. Chiodaroli.   On the energy equality for the 3D Navier-Stokes equations. Nonlinear Anal. 192 (2020), 111704, 24 pp.




 
\bibitem{[BCS]}
L. C. Berselli, E. Chiodaroli and R. Sannipoli.
Energy conservation for 3D Euler and Navier-Stokes equations in a bounded domain. Applications to Beltrami flows.
 J.
Nonlinear Sci. 35 (2025), no. 1, Paper No. 10, 30 pp.
 \bibitem{[CC]}
 D. Chae and J. Lee.  On the geometric regularity conditions for the 3D Navier–Stokes
equations. Nonlinear Anal. 151 (2017), 265--273.



	\bibitem{[CKN]}
			L. Caffarelli,  R. Kohn and L. Nirenberg.  Partial regularity
			of suitable weak solutions of Navier-Stokes equation,   Comm. Pure. Appl. Math.,     35  (1982), 771--831.




\bibitem{[CF]}
P. Constantin and C. Fefferman. Direction of vorticity and the
problem of global regularity for the Navier-Stokes equations. Indiana Univ.
Math. J., 42 (1993), 775--789.


\bibitem{[ESS]}
L. Escauriaza,  G. Seregin and V. \v{S}ver\'ak,  On $L^{\infty} L^{3}$ -solutions to the Navier–stokes equations and Backward uniqueness.
Russ. Math. Surv. 58 (2003), 211--250.





\bibitem{[Galdi]} G. P. Galdi. An introduction to the Navier-Stokes initial-boundary value problem, in: Fundamental Directions in Mathematical Fluid Mechanics, in: Adv. Math. Fluid Mech., Birkh\"auser, Basel, 2000,   1--70.




\bibitem{[GKT]}
 S. Gustafson,  K. Kang and T.  Tsai, Regularity criteria for suitable weak solutions of the Navier-Stokes equations near the boundary. J. Differential Equations, 226 (2006),   594--618.




 \bibitem{[KP1]}
C. E. Kenig,  G. Ponce and L. Vega, Well-posedness and scattering results for the generalized Korteweg-de
Vries equation via the contraction principle. Comm. Pure Appl. Math. 46 (1993), no. 4, 527-620


\bibitem{[Hopf]}
E. Hopf. Uber die Anfangswertaufgabe fur die hydrodynamischen Grundgleichungen, Math. Nachr., (German) 4   (1950), 213--231.














 \bibitem{[Leray1]}J. Leray. Sur le mouvement d\'eun liquide visqueux
emplissant l\'espace, Acta Math.,  63  (1934),  193--248.

 \bibitem{[RS]}
J. Robinson and W. Sadowski. On the dimension of the singular set of solutions to the
Navier–Stokes equations. Commun. Math. Phys. 309 (2012), 497--506.
   \bibitem{[Serrin]}
J. Serrin,  On the interior regularity of weak solutions of the Navier–Stokes equations. Arch. Ration. Mech. Anal. 9 (1962),
187--195.

\bibitem{[Struwe]}M.   Struwe, On partial regularity results for the Navier–Stokes equations. Commun. Pure Appl. Math. 41 (1988), 437--458.

\bibitem{[Struwe2]} M.   Struwe, On a Serrin-type regularity criterion for the Navier–Stokes equations in terms of the pressure. J. Math.
Fluid Mech. 9 (2007), 235--242.
\bibitem{[TZ]}
Z. Tan and J. Zhou.
The Estimate of Singular Set of Weak Solution to MHD Equations.
J. Math. Fluid Mech. 28 (2026), 39, 1-29.
 

  \bibitem{[WW]} Y. Wang and G. Wu.   Fractal dimension of potential singular points set in the Navier-Stokes equations under supercritical regularity. Proc. Roy. Soc. Edinburgh Sect. A, 154 (2024), 727--745.
 \bibitem{[WWY]}Y. Wang, W. Wei and Y. Ye.
Energy identity of weak solutions in the Navier-Stokes
equations via the pressure. In preparation. 2026.


     \bibitem{[WYY]} Y. Wang, J. Yang and Y. Ye,
  Energy Equality Criteria in the Navier–Stokes Equations Involving the Pressure.
J. Math. Fluid Mech. (2025) 27:14.


\bibitem{[Popkin]}
 H. Popkin.
  Analysis of viscous, incompressible fluids and related equations. Thesis. 2026.





\bibitem{[Zhang]}
		Z.	Zhang.  Remarks on the energy equality for the non-Newtonian fluids. J. Math. Anal. Appl. 480 (2019),  9 pp.



\bibitem{[Zhou1]} Y. Zhou. Regularity criteria in terms of pressure for the 3-D Navier-Stokes equations in a generic domain. Math.
Ann. 328 (2004) 173-192.
 \bibitem{[Zhou2]} Y. Zhou. On regularity criteria in terms of pressure for the Navier-Stokes equations in $\mathbb{R}^{3}$. Proc. Amer. Math.
 Soc. 134 (2005) 149--156.
\bibitem{[Zhou3]} Y. Zhou. On a regularity criterion in terms of the gradient of pressure for the Navier-Stokes equations in $\mathbb{R}^{n}$.
Z. Angew. Math. Phys. 57 (2006) 384--392.









\end{thebibliography}
	\end{document}